\documentclass[a4paper]{article}
\usepackage[T1]{fontenc}
\usepackage{lmodern}
\usepackage[margin = 20mm]{geometry}
\usepackage{amsmath, amssymb}
\usepackage{amsthm}
\usepackage{mathrsfs}
\usepackage{bm}
\usepackage{microtype}
\usepackage[hidelinks]{hyperref}

\numberwithin{equation}{section}
\theoremstyle{definition}
\newtheorem{theorem}{Theorem}[section]
\newtheorem{lemma}[theorem]{Lemma}
\newtheorem{proposition}[theorem]{Proposition}
\newtheorem{corollary}[theorem]{Corollary}

\DeclareMathOperator{\Ad}{Ad}
\DeclareMathOperator{\Ind}{Ind}
\DeclareMathOperator{\Lie}{Lie}
\DeclareMathOperator{\vol}{vol}
\DeclareMathOperator{\covol}{covol}
\DeclareMathOperator{\supp}{supp}
\DeclareMathOperator{\CT}{CT}
\DeclareMathOperator{\ord}{ord}
\DeclareMathOperator{\pr}{pr}
\DeclareMathOperator{\Contr}{Contr}
\DeclareMathOperator{\Hom}{Hom}
\DeclareMathOperator{\Frac}{Frac}

\begin{document}

\title{Local--global weighted unipotent expansion\\
over function fields of sufficiently large characteristic}
\author{Kirill Ladny}
\date{}
\maketitle

\begin{abstract}
Let~$G$ be a~connected reductive group over a~global function field~$F$ of~characteristic~$p$,
with~$p \nmid |W_{\mathrm{abs}}(G)|$.
We~construct singular local weighted unipotent distributions and expand the canonically
extracted global unipotent contribution in~terms of~these distributions.
The construction applies to~every smooth automorphic character trivial on~the adelic points of~the maximal~$F$-split central torus.
\end{abstract}

\section{Introduction}

This paper continues the study of~the geometric side of~the Arthur--Selberg trace formula over
global function fields.
It builds on the work of Labesse and Lemaire~\cite{LL} and its further development by Lemaire~\cite{Le}.
The monograph~\cite{LL} establishes the twisted trace formula in positive characteristic, with
a coarse geometric expansion and a fine spectral expansion.
It develops reduction theory, the truncation formalism, the calculus of~$(G, M)$-families, and
the combinatorics of discrete heights on which our work is based.
In particular, \cite[Sections 1.7 and 11.3]{LL} studies the polynomial--exponential dependence
on truncation parameters and describes an extraction procedure based on passing to lattices
with decreasing mesh.
These results underlie our canonical extraction.

Lemaire~\cite{Le} develops the theory of rational unipotent~$F$-strata and establishes the
corresponding fine expansion of the unipotent contribution, with no restriction on the positive
characteristic.
He leaves the decomposition into products of~local distributions for~subsequent work.
We~use the~geometry of~rational strata, the convergence of~grouped kernels,
and the~reduction estimates of~\cite{Le}.

For connected reductive groups~$G$ in~the untwisted setting, under the assumption~$p \nmid |W_{\mathrm{abs}}(G)|$, we~construct singular local weighted unipotent distributions
and express the canonically extracted global unipotent contribution in~terms of~them.
The~coefficients attached to~sources~$u \in M(F_S)$ are~defined within the~Levi subgroup~$M$
itself and, for fixed data on~$M$, are independent of~the ambient group.
The~expansion and~its~properties are~stated in Theorem~\ref{t:main}.

Following Arthur, we~define the~singular local distributions as~limits of~regularized sums over
intermediate Levi subgroups.
To~prove that these limits exist in~positive characteristic (Theorem~\ref{t:sing}), we~replace
the exponential map and the~Jacobson--Morozov theorem~\cite[\S\S\,5, 6]{Ar1} with Springer
isomorphisms~$\sigma_H\colon \mathcal{N}(\mathfrak{h}) \xrightarrow{\sim} \mathcal{U}_H$
compatible with Levi projections, and~associated cocharacters defined over~$F_v$.
In~particular, we~use~$\sigma_H$ to~transfer orbital measures from the~nilpotent variety to~the~unipotent variety.

In~Arthur's work, the~family of~truncated integrals is~polynomial in~the~parameter~$T$, and~the~global distribution is~obtained by~substituting~$T = T_0$ \cite{Ar4}.
Over function fields, this family has~the~form~\(F(T) = \sum_{\alpha} T^\alpha b_\alpha(T)\),
where
the~coefficients~\(b_\alpha\) are~periodic with~respect to~a~common~lattice~\(\Pi\).
After arithmetic~continuation, we replace each~coefficient by~its~average over~\(V/\Pi\) and~evaluate the resulting~polynomial at~\(T_0\):
\newcommand{\periodaverage}[1]{\int_{V/\Pi} #1\,d\bar{t}}
\newcommand{\extractat}[1]{\mathcal{E}_{#1}}
\begin{equation*}
  \extractat{T_0} F = \sum_\alpha T_0^\alpha\periodaverage{b_\alpha(t)}, \qquad
  \int_{V/\Pi} d\bar{t} = 1.
\end{equation*}
We~call this~procedure canonical~extraction.
An~outline of~the proof is~given in~Subsection~\ref{s:plan}.

The extension to~twisted~spaces, including semisimple~descent and the~assembly of~the~full fine
geometric expansion in~sufficiently large~characteristic, will~be~treated in~a~separate~paper.

\section{Notation and the main theorem}\label{s:main}

The~unipotent~contribution depends on~the~truncation~parameter through polynomials with
periodic~coefficients.
Canonical~extraction averages these~coefficients and~evaluates the resulting~polynomial at~a~fixed reference~point.
For~the~class of~coefficients defined in~Lemma~\ref{t:extr}, this~means
\begin{equation*}
  F(T) = \sum_\alpha T^\alpha b_\alpha(T), \qquad
  \extractat{T_0} F = \sum_\alpha T_0^\alpha\periodaverage{b_\alpha(t)},
\end{equation*}

where~\(V\) is the~truncation~space, \(\Pi\) is a~common~period~lattice for all the functions~\(b_\alpha\), and~\(d\bar{t}\) is~normalized Haar~measure.
Only~admissible Levi subgroups occur in~(\ref{e:exp}). The~inverse~problem, that
of~recovering the function of~\(T\), involves also~the~finite central~phases of
Section~\ref{s:rec}.

Let~\(\mathbb{F}_q\) denote the constant~field of~the function field~\(F\), and~let~\(\mathbb{A}\)
denote its~ring of~adeles.
Fix a connected reductive group~$G/F$ such that
\begin{equation}
  p=\operatorname{char} F \nmid |W_{\mathrm{abs}}(G)|.
  \label{e:char}
\end{equation}
The ambient group~$H$ is an~$F$-Levi subgroup of~$G$.
Choose compatible minimal Levi subgroups and parabolics, admissible maximal
compact subgroups and quotient measures. For~$T_{0,H}$ use the height cocycle
on rational representatives in the normalizer (cf. the proof of
Proposition~\ref{t:gcov}). Under projection to the height space of a standard
Levi subgroup~$L$ this vector must give~$T_{0,L}$.
Let $A_H$ denote the maximal~$F$-split central torus of~$H$.
Put
\[
  [H]=A_H(\mathbb A)H(F)\backslash H(\mathbb A),\qquad
  \mathfrak a_H=\Hom_{\mathbb Z}(X^*(H)_F,\mathbb R),\qquad
  \langle\chi,H_H(x)\rangle=\log_q |\chi(x)|_{\mathbb A}.
\]
Fix a rational positive-definite Weyl-invariant inner product on the ambient height space.
Use it to define orthogonal complements and projections.
For~$M \subset H$, these realize~$\mathfrak a_M^H=\mathfrak a_M/\mathfrak a_H$.
Each local height then contributes to this global height, so that~$\langle \chi,H_{M,v}(x_v) \rangle=\log_q |\chi(x_v)|_v$
and~$H_M=\sum_v H_{M,v}$.
Arthur families are contracted after restriction to the relevant global height space, including
at places where the local split center is larger than the global one.

Let~$\mathcal L^H$ be the set of~$F$-Levi subgroups of~$H$ containing~$M_0$.
Write~$\mathcal P^H(M)$ for the set of parabolic subgroups of~$H$ with Levi subgroup~$M$, and~$\mathcal F^H(M)$ for the set of all parabolic subgroups of~$H$ containing~$M$.
Put
\begin{equation}
  D_H=H_H(H(\mathbb A)),\qquad B_H=H_H(A_H(\mathbb A)),\qquad
  \mathfrak c_H=D_H/B_H,\qquad c_M^H=|W_0^M|/|W_0^H|.
  \label{e:deg}
\end{equation}
Here~$W_{\mathrm{abs}}$ is the absolute Weyl group, whereas~$W_0^H=N_H(M_0)(F)/M_0(F)$
is the relative Weyl group.
In constructions involving degrees, we use the lattices~(\ref{e:deg}), retaining their indices.
On each Levi fix a product Haar measure~$dh_H$ independently of the ambient group.
Transport it by rational conjugation.
The ambiguity has modulus one since this action has finite order modulo inner conjugation.
In every containing Levi use the same full-centralizer measure.
For~$P \subset Q = LN_Q \subset H$,
\begin{equation*}
  K_L = K_H \cap L, \quad \int_{K_H}dk = 1, \quad
  \vol_{dn_Q}\bigl(N_Q(F)\backslash N_Q(\mathbb A)\bigr) = 1, \quad
  N_P = N_{P \cap L}N_Q, \quad dn_P = dn_{P \cap L}\,dn_Q.
\end{equation*}
For~$E \in \{F_v, F_S, \mathbb A\}$, define~$\iota_Q := \iota_Q^H(E) > 0$ by
\begin{equation*}
  \int_{H(E)}F(x)\,dh_H(x)
    = \iota_Q\int_{K_{H, E}}\int_{L(E)}\int_{N_Q(E)} F(nlk)\delta_Q(l)^{-1}\,dn\,dh_L(l)\,dk.
\end{equation*}
Successive Iwasawa decomposition, compact probability averaging, and product measures give
\[
  \iota_P^H(E) = \iota_Q^H(E)\iota_{P \cap L}^L(E), \qquad \iota_H^H(E) = 1,
\]
\begin{equation*}
  \iota_Q^H(F_S) = \prod_{v \in S}\iota_Q^H(F_v), \qquad
  \iota_Q^H(\mathbb A) = \prod_v\iota_Q^H(F_v).
\end{equation*}
Common centralizer measures give the quotient factor~$\kappa_R := \iota_R^H(F_v)$.
For central quotients, use counting measure on degrees and probability measure on compact
kernels:
\[
  \vol\bigl(A_L(F)\backslash A_L(\mathbb A)^1\bigr) = 1, \qquad
  \kappa_{L/H} := \covol(B_L/B_H) = 1,
\]
\begin{equation*}
  0 \longrightarrow B_M/B_N \longrightarrow B_L/B_N \longrightarrow B_L/B_M\longrightarrow0
  \quad \Longrightarrow \quad \kappa_{L/N} = \kappa_{L/M}\kappa_{M/N}.
\end{equation*}
Bases adapted to the exact sequence give compatible quotient measures.
We include~\( \iota_Q\delta_Q^{1/2} \) in the constant term.

A representative and a quotient measure normalize the local orbital value.
The brackets pair its one-dimensional normalization space with its dual.
Scaling the value by~\( c \in \mathbb{C}^\times \) scales the coefficient by~\( c^{-1} \).

Fix a~smooth automorphic character
\begin{equation}
  \omega\colon H(\mathbb{A}) \longrightarrow \mathbb{C}^\times, \qquad
  \omega|_{A_H(\mathbb{A})H(F)} = 1.
  \label{e:omega}
\end{equation}
We call~\( \omega \) \emph{centrally trivial} under this hypothesis.
Condition~(\ref{e:omega}) allows us to evaluate the character on a class in~\( [H] \)
using any representative.

\begin{lemma}\label{t:char}
The character~\( \omega \) has finite image and is unitary.
For the unipotent radical~\( N \) of an~\( F_v \)-parabolic, every smooth character of~\( H(F_v) \)
is trivial on~\( N(F_v) \). For an~\( F \)-parabolic, every smooth automorphic character
of~\( H(\mathbb{A}) \) is trivial on~\( N(\mathbb{A}) \).
\end{lemma}

\begin{proof}
By~smoothness and~(\ref{e:omega}), the~subgroup~\( \ker\omega \) is~open and~contains~\( A_H(\mathbb{A})H(F) \).
Thus the projection
$[H] \twoheadrightarrow H(\mathbb{A})/\ker\omega$
has~open fibers carried
to~one~another by~right translations.
Their common mass~$c > 0$ gives
\begin{equation*}
  m := [H(\mathbb{A}):\ker\omega] = \frac{\vol([H])}{c} < \infty, \qquad
  \omega^m = 1, \qquad
  |\omega| = 1.
\end{equation*}
For~$N = R_u(P)$, where~$P \subset H$ is an~$F_v$-parabolic subgroup, choose an~$F_v$-cocharacter~$\lambda$ contracting~$N$.
For a smooth character~$\eta$ and~$n \in N(F_v)$,
\begin{equation*}
  \eta(n) = \eta(\lambda(t)n\lambda(t)^{-1}) \xrightarrow[t \to 0]{} \eta(1) = 1.
\end{equation*}
The~adelic assertion follows from continuity and~the~density in~$N(\mathbb{A})$ of~the~subgroup
of~elements with only finitely many nonidentity components.
\end{proof}

The~restrictions of~the~character to~compact subgroups may be~nontrivial, and~its~values may
vary within a single height sector, that is, a~fiber of~the map~$[x] \mapsto H_H(x) \bmod B_H$.

Choose a~nonempty finite~$S$ containing the ramified places and the exceptions of~the integral
models, Levi and radical measures, and rational normalizer representatives.
Put~$F_S = \prod_{v \in S}F_v$ and~$\omega_S = \prod_{v \in S} \omega_v$.
For~$v \notin S$,
\begin{equation*}
  \omega_v|_{K_{H, v}} = 1, \quad
  \vol_{dh_H}(K_{H, v}) = \vol_{dh_L}(K_{L, v})
  = \vol_{dn_Q}(N_Q(F_v) \cap K_{H, v}) = 1, \quad
  \iota_Q^H(F_v) = 1, \quad
  (\mathbf{1}_{K_{H, v}})_Q^{\omega_v} = \mathbf{1}_{K_{L, v}}.
\end{equation*}
Extend test functions~$f_S \in C_c^\infty(H(F_S))$ by~$f = f_S \otimes \mathbf{1}_{K_H^S}$.
When necessary, enlarge~$S$ to~account for a~finite collection of~test functions obtained by~descent.
Unless otherwise specified, the support, level, and character are fixed, and constants may
depend on~these data.
Put~$f^y(g) = f(ygy^{-1})$.
The following properties should be distinguished:
\begin{equation}
  \mathcal{L}_\omega^H = \{M \in \mathcal{L}^H:\omega|_{A_M(\mathbb{A})} = 1\}, \qquad
  \omega_S|_{Z_M(u)(F_S)} = 1.
\end{equation}
We~call a~subgroup~$M$ \emph{admissible} if~$M \in \mathcal{L}_\omega^H$.
A \emph{local source} is~a~unipotent element~$u \in M(F_S)$ considered up~to conjugacy in~$M(F_S)$.
A~source is~called \emph{admissible} if~$\omega_S$ is~trivial on~the~full centralizer~$Z_M(u)(F_S)$.
Define
\begin{equation}
  \mathcal{U}_{\omega|_M}(M, S) =
  \left\{[u]_S
    \in \operatorname{im}\bigl(\mathcal{U}_M(F) \longrightarrow
    M(F_S)\backslash\mathcal{U}_M(F_S)\bigr):
  \omega_S|_{Z_M(u)(F_S)} = 1\right\},
\end{equation}
where the~quotient denotes passage to~conjugacy classes.
These sets are~finite.

A~measure is \emph{concentrated on} a~Borel set~$B$ when its~total variation vanishes outside~$B$.
Its~topological support may meet the~boundary of~$B$.

\begin{theorem}\label{t:main}
Under assumption~(\ref{e:char}), the~following holds for~all~pairs~\( (H, \omega) \) satisfying~(\ref{e:omega}).
\begin{enumerate}
\item For~every admissible local source~\( u \), the~full regularized sum converges to~the~distribution~\( J_M^{H, \omega_S}(u, \cdot) \).
This complex Radon measure is~concentrated on~\( \prod_{v \in S}(\Ind_{M_{F_v}}^{H_{F_v}}\mathcal{O}_{u_v})(F_v) \).
Its~total variation gives zero mass to the~lower-dimensional geometric boundaries.
The~measure obeys the~covariance and~splitting identities below.
When~\( M = H \), it~is~the~ordinary orbital measure
\begin{equation}
  O_{u, \omega_S}^H(f) = \int_{Z_H(u)(F_S)\backslash H(F_S)}
  f(x^{-1}ux)\omega_S(x)\,d\dot{x}.
\end{equation}
\item For~the~original global unipotent family, canonical extraction yields
\begin{equation} \label{e:exp}
  J_{H, S}^\omega(f_S) =
  \sum_{M \in \mathcal{L}_\omega^H}c_M^H
  \sum_{u \in \mathcal{U}_{\omega|_M}(M, S)}
  \left\langle a^{M, \omega|_M}(S, u), J_M^{H, \omega_S}(u, f_S)\right\rangle.
\end{equation}
The sum over~\( \Ind_M^H\mathcal{O}_u = Y \) gives the restriction of the measure
to the~\( Y \)-stratum.
In each rank we subtract the proper Levi terms and expand the remainder
uniquely in orbital measures.
This fixes~\( a^{M, \omega|_M}(S, u) \) within~\( M \), given its global character and its normalizations.
For admissible~\( u = 1 \),
\begin{equation} \label{e:id}
  a^{H, \omega}(S, 1) =
  \begin{cases}
    \vol([H]), & \omega = 1\text{ globally}, \\
    0, & \omega \neq 1\text{ globally}.
  \end{cases}
\end{equation}
\item The affine transition maps for~\( S \subset S' \) compose, with the full proper
Levi correction~(\ref{e:lcorr}). Fourier inversion on~\( \mathfrak{c}_H \) separates the
height sectors. Inversion over strict Levi chains recovers the family as a
function of~\( T \), including the finite oscillations and the values on the walls.
\end{enumerate}
\noindent
In~the~chosen orbital basis, replacing~\( u \) by~\( u'=m^{-1}um \) changes the~local value and~the~coefficient according to
\begin{equation}
  J_M^{H,\omega_S}(u',f)=\omega_S(m)^{-1}J_M^{H,\omega_S}(u,f),\qquad
  a^{M,\omega|_M}(S,u')=\omega_S(m)a^{M,\omega|_M}(S,u).
\end{equation}
The~recursion defining the~coefficients is~described in~Section~\ref{s:coef}.
\end{theorem}

\subsection{Strategy of the proof}\label{s:plan}

We isolate the contribution of a geometric orbit in~(\ref{e:exp}) by subtracting
the localization on its boundary from that on its closure (Section~\ref{s:loc}).
Here we need the continuation of Section~\ref{s:rec}. The local factors
come from Section~\ref{s:reg}. Once we subtract the terms for proper Levi
subgroups, covariance (Section~\ref{s:cov}) leaves an equivariant
distribution. Its ordinary orbital expansion gives the remaining
coefficients (Section~\ref{s:coef}).
We do this in each Levi subgroup, proceeding by induction on semisimple rank.

\section{Rational unipotent geometry}

In~this section take~$k = F$ or~$F_v$ and~consider only Levi subgroups defined over~$k$.
Nothing in~(\ref{e:char}) requires~$k$ to be~perfect.

\begin{proposition}\label{t:spr}
For~every~$F$-Levi~$H \subset G$, the~nilpotent orbits in~its~Lie algebra and
the~unipotent orbits in the group are~separable. Their scheme-theoretic stabilizers are~smooth.
One~can choose a~Springer isomorphism~$\sigma_G$ defined over~$F$
which restricts simultaneously to~$H$-equivariant isomorphisms
$\sigma_H\colon \mathcal{N}(\mathfrak{h}) \longrightarrow \mathcal{U}_H$
satisfying, for every parabolic subgroup~$P = MN \subset H$,
\begin{equation*}
  \pi_M\sigma_H
    = \sigma_M\pi_{\mathfrak{m}} \quad
    \text{on }\mathcal{N}(\mathfrak{h}) \cap \mathfrak{p}, \qquad
  \sigma_H(X + \mathfrak{n}) = \sigma_M(X)N \quad (X \in \mathcal{N}(\mathfrak{m})).
\end{equation*}
Here we project onto the Levi subgroup on the left and onto its Lie
algebra on the right. Every~$u \in \mathcal{U}_H(k)$ belongs
to~$R_u(P)(k)$ for some~$k$-parabolic subgroup~$P$.
If~$k = F_v$, then~$
  |H(k)\backslash\mathcal{U}_H(k)| < \infty
$,
and~$H(k) \cdot u$ is~open in~$(H \cdot u)(k)$.
\end{proposition}

\begin{proof}
Let~$C = \operatorname{Rad}(H)$ and~write~$
  H_{\mathrm{sc}} \to H_{\mathrm{der}}
$
for~the~simply
connected cover.
For the multiplication map~$C \times H_{\mathrm{sc}} \to H$, the second
projection embeds the kernel in~$Z(H_{\mathrm{sc}})$. Its order can thus
have only prime divisors of~$|W_H|$, the order of the absolute Weyl group,
which also divides~$|W_G|$. This proves separability.
The~root system tables show that the~characteristic is~very good, and~the~source has~simply
connected derived group.
A~nondegenerate invariant form over~$k$ can~be~obtained from a~rational point of~the~nonempty
open set~where the~determinant is nonzero.
Such a~point exists because~$k$ is infinite.
Thus~$H$ is~$k$-standard~\cite[\S\,2]{McN} and~$D$-standard~\cite[\S\,3.2]{MT}.
Smoothness and the Springer isomorphism follow from~\cite[Proposition 6]{McN} and~\cite[\S\,3.3]{MT}.

For~$H = Z_G(A_H)$, restrict~$\sigma_G$ to~the reduced~$A_H$-fixed loci.
Take a cocharacter~$\lambda$ defining~$P$. The two Levi projections are
given by passage to the limit as~$t \to 0$.
The Springer isomorphism and its inverse commute with passage to the limit,
by regularity and equivariance. In particular they identify the two fibers
$\pi_{\mathfrak{m}}^{-1}(X) = X + \mathfrak{n}$,
$\pi_M^{-1}(\sigma_M(X)) = \sigma_M(X)N$.
The same argument applies after extension of~scalars and passage to~local Levi subgroups.

For~$X \in \mathcal{N}(\mathfrak{h})(k)$, separability of~the orbit map and~\cite[Theorem
26]{McN} give an~associated~$k$-cocharacter $\lambda$:
\begin{equation*}
  \Ad(\lambda(t))X = t^2X, \qquad
  \lambda(t)\sigma_H(X)\lambda(t)^{-1} = \sigma_H(t^2X) \xrightarrow[t \to 0]{} \sigma_H(0) = 1.
\end{equation*}
Thus~$\sigma_H(X) \in R_u(P_\lambda)(k)$.

By~\cite[Theorem 40]{McN},
$\#\bigl(H(F_v)\backslash\mathcal{U}_H(F_v)\bigr) < \infty$.
Smoothness of~the~orbit map and~the~nonarchimedean implicit function theorem imply that~$H(F_v) \cdot u$ is~open in~$(H \cdot u)(F_v)$.
\end{proof}

\begin{proposition}\label{t:ind}
Let~$P = MN \subset H$ be~$k$-parabolic and~$\mathcal O \subset \mathcal U_M$
a~geometric
orbit through a~$k$-point~$u$.
Its induced orbit~$\mathcal O' = \Ind_M^H\mathcal O$
is~defined over~$k$, has~a~$k$-point and~satisfies~$\dim\mathcal O' = \dim\mathcal O + 2\dim N$.
Induction is transitive and independent of~the parabolic with Levi factor~$M$.
Also~$\mathcal O' \cap uN$ is nonempty and~$k$-open in~$uN$.
\end{proposition}

\begin{proof}
The~dimension formula, transitivity, and~independence of~$P$ are~standard properties of~Lusztig--Spaltenstein induction.
For compatibility with induction of~rational strata under~(\ref{e:char}), see~\cite[Lemmas
3.7.10, 3.7.14, Remark 3.7.15, and Proposition 3.7.16]{Le}.

By~definition, $\mathcal O' \cap \mathcal O N$ is open dense in~$\mathcal O N$.
Since~$M$ normalizes~$N$,
\[
  \varnothing \neq \mathcal O' \cap \mathcal O N = M \cdot (\mathcal O' \cap uN), \qquad
  \mathcal O' \cap uN \neq \varnothing.
\]
Put~$d = \dim\mathcal O'$.
The other orbits in~$H \cdot (\mathcal O N)$ have smaller dimension.
By~smoothness of~the stabilizers, for $x \in uN$,
\[
  x \in \mathcal O' \iff \dim Z_H(x)
    = \dim H - d \iff \operatorname{rank}(\Ad(x) - 1) = d.
\]
Consequently,
\[
  \mathcal O' \cap uN = \bigcup_\Delta\{x \in uN:\Delta(x) \neq 0\},
\]
where~$\Delta$ ranges over the minors of~order~$d$ of~$\Ad(x) - 1$ in~a~$k$-basis
of~$\mathfrak h$.
Since~$N$ is~$k$-split and~$k$ is infinite,
\[
  uN\simeq_k\mathbb A_k^{\dim N} \quad \Longrightarrow \quad
    (\mathcal O' \cap uN)(k) \neq \varnothing.
\]
\end{proof}

\begin{proposition}\label{t:rat}
Let~$\mathcal O$ be~the~geometric orbit of~$u \in \mathcal U_H(F)$, and~let~$S$ be~a~finite
nonempty set of~places.
Every~$H(F_S)$-orbit in~$\prod_{v \in S} \mathcal O(F_v)$ contains the diagonal image of~an~element of~$\mathcal O(F)$.
Consequently, the image of~$\mathcal U_H(F)$ in~the finite product of~the sets of~local
rational unipotent orbits is finite.
\end{proposition}

\begin{proof}
Under~(\ref{e:char}) the stratum of~$u$ is~$\mathcal O(F)$ and its local strata are~$\mathcal O(F_v)$ \cite[Proposition 3.5.7]{Le}.
Choose a rational optimal blade~$Y \subset \mathcal O(F)$ with affine~$F$-space~$X$.
Base change gives
\[
  Y_S \subset X(F_S)\text{ open}, \qquad
  Y = X(F) \cap Y_S, \qquad
  H(F_S)Y_S = \mathcal O(F_S).
\]
The base point is regular since~$H$ is smooth.
By~\cite[Lemmas C.2.1 and C.3.1]{Le},
$\overline{X(F)}^{\mathrm{top}} = X(F_S)$,
and~$Y$ is
dense in~$Y_S$.

Let~$\Omega = \prod_{v \in S}\Omega_v$ be an~$H(F_S)$-orbit in~$\mathcal O(F_S)$, open by~Proposition~\ref{t:spr}.
Invariance and~$H(F_S)Y_S = \mathcal O(F_S)$ give~$\Omega \cap Y_S \neq \varnothing$.
Openness in~$Y_S$ gives~$\Omega \cap Y \neq \varnothing$ and~$\Omega \cap \mathcal{O}(F) \neq \varnothing$.
For finiteness,
\begin{equation*}
  \#\bigl(H(F_S)\backslash\mathcal{O}(F_S)\bigr)
    = \prod_{v \in S}\#\bigl(H(F_v)\backslash\mathcal{O}(F_v)\bigr) < \infty.
\end{equation*}
\end{proof}

\begin{proposition}\label{t:meas}
For~$u \in \mathcal{U}_H(F_v)$, put~$C_u = Z_H(u)(F_v)$ and~$\mathcal{O}_u = \{x^{-1}ux:x \in H(F_v)\}$.
The group~$C_u$ is unimodular, and
\begin{equation*}
  \mu_u(f) = \int_{C_u\backslash H(F_v)} f(x^{-1}ux)\,d\dot{x}
\end{equation*}
is a~nonzero positive Radon measure, with
\begin{equation*}
  \mu_u\bigl(H(F_v) \setminus \mathcal{O}_u\bigr) = 0, \qquad
  \supp\mu_u = \overline{\mathcal{O}_u}^{\mathrm{top}}.
\end{equation*}
For smooth characters~$\eta_v:H(F_v) \to S^1$ with~$\eta_v|_{C_u} = 1$,
\begin{equation*}
  \mu_{u, \eta_v}(f) = \int_{C_u\backslash H(F_v)} f(x^{-1}ux)\eta_v(x)\,d\dot{x}, \qquad
  |\mu_{u, \eta_v}| = \mu_u.
\end{equation*}
Consequently, $\mu_{u, \eta_v}$ is a~complex Radon measure.

For finite~$S$, take products of~measures:
\begin{equation*}
  \mu_{u, \eta_S} = \bigotimes_{v \in S}\mu_{u_v, \eta_v}, \qquad
  |\mu_{u, \eta_S}| = \bigotimes_{v \in S}\mu_{u_v}, \qquad
  \eta_S = \prod_{v \in S}\eta_v.
\end{equation*}
\end{proposition}

\begin{proof}
The form~$\Omega_X([A, X], [B, X]) = \kappa(X, [A, B])$
is nondegenerate, alternating, and~$Z_H(X)$-invariant.
By \cite[Lemma 43]{McN}, there is~an~invariant orbital measure~$\mu_X$, and~the~centralizer is~unimodular.
For~$u = \sigma_H(X)$, put~$\mu_u = (\sigma_H)_*\mu_X$.
By~\cite[Theorem 45]{McN}, $\mu_u(C) < \infty$ for every compact~$C \subset H(F_v)$.
The~orbit is~locally closed and~Borel, so~$\mu_u$ is~a~Radon measure.

On~$Z_H(u)(F_v)\backslash H(F_v)$, we~have
\begin{equation*}
  [g] \longmapsto \omega_v(g)\text{ is well defined} \iff \omega_v|_{Z_H(u)(F_v)} = 1, \qquad
  |\omega_v| = 1 \implies |O_{u, \omega_v}^H| = O_{u, 1}^H.
\end{equation*}
For finite products, apply Tonelli's theorem.
\end{proof}

\section{Chamber functions and Arthur families}\label{s:cham}

For standard parabolic subgroups~$P \subset Q$, let~$\Delta_P^Q$ denote the set of~simple roots
in~$\mathfrak a_P^Q$, and let~$\widehat\Delta_P^Q$ denote the set of~fundamental weights of~the system~$\Delta_P^Q$.
Let~$\tau_P^Q$ and~$\widehat\tau_P^Q$ be the characteristic functions of~the regions where all
the forms in~$\Delta_P^Q$ and~$\widehat\Delta_P^Q$, respectively, are strictly positive.
When~$P = Q$, both functions equal~$1$.
Values on walls are computed after projecting the argument onto~$\mathfrak a_P^Q$.
The root and dual chamber functions satisfy the following inversion identities:
\begin{equation*}
  \sum_{P \subset R \subset Q}(-1)^{\dim\mathfrak a_R^Q}\tau_P^R(h)\widehat\tau_R^Q(h)
  = \delta_{P, Q}, \qquad
  \sum_{P \subset R \subset Q}(-1)^{\dim\mathfrak a_P^R}\widehat\tau_P^R(h)\tau_R^Q(h)
    = \delta_{P, Q}.
\end{equation*}
For both identities we subdivide~$\mathfrak{a}_P^Q$ along the root and weight walls.
On each nontrivial interval the alternating sum over the faces is zero.

We translate the second chamber by~$X$ and write
\begin{equation*}
  \Gamma_Q^H(h, X) = \Gamma'_Q(h, X)
    = \sum_{Q \subset R \subset H}(-1)^{\dim\mathfrak{a}_R^H}\tau_Q^R(h)\widehat{\tau}_R^H(h - X).
\end{equation*}
For fixed~$X$, cancellation of faces along each unbounded chamber ray gives bounded
support in~$\mathfrak{a}_Q^H$. For a parabolic~$Q = L_QN_Q$, write~$H_Q$ for the
height of the Iwasawa Levi component and put
\[
  u_Q(k, y) = \int_{\mathfrak{a}_{L_Q}^H}\Gamma'_Q(h, -H_Q(ky))\,dh.
\]

\noindent The measures on the height spaces and their quotients are those of Section~\ref{s:main}.

For a transverse pair of Levi subgroups put
\begin{equation*}
  d_M^H(L_1, L_2)
    = \left|\det\bigl(\mathfrak{a}_M^{L_1} \oplus \mathfrak{a}_M^{L_2} \longrightarrow
    \mathfrak{a}_M^H\bigr)\right|.
\end{equation*}
For all pairs for which the displayed map fails to be an isomorphism, we set the
factor equal to zero. For the remaining pairs, a vector in general position in the
image determines which parabolic subgroups~$Q_i$ with Levi factors~$L_i$ occur in
the splitting formula.

\begin{lemma}\label{t:fam}
We work on the real height space~\( \mathfrak{a}_M^H = \mathfrak{a}_M/\mathfrak{a}_H \).
Fix a Levi subgroup~\( E \subset H \).

For~\( \lambda \in (\mathfrak{a}_M^H)^*_{\mathbb{C}} \) define
\begin{equation*}
  \theta_P(\lambda) = \covol(\mathbb{Z}\Delta_P^\vee)^{-1}
  \prod_{\alpha \in \Delta_P}\langle\lambda, \alpha^\vee \rangle,
  \qquad
  \Contr_M^H(c) =
  \left.\sum_{P
    \in \mathcal{P}^H(M)}\frac{c_P(\lambda)}{\theta_P(\lambda)}\right|_{\lambda = 0},
\end{equation*}
where~\( c \) is a holomorphic family. We require the germs for neighboring chambers
to agree on the intervening wall.
The sum is regular at~\( 0 \). Its value on the geometric family~\( c \)
of exponentials~\( \exp(-\langle\lambda, H_P(z)\rangle) \) is
Arthur's weight~\( v_M^H(z) \).
Write~\( z = n_Qm_Qk_Q \) in Iwasawa coordinates for~\( Q \). Then
\begin{equation}
  v_E^H(zy) = \sum_{Q \in \mathcal{F}^H(E)}v_E^{L_Q}(m_Q)u_Q(k_Q, y).
  \label{e:shift}
\end{equation}
For the product of two holomorphic families~\( c, d \) on the same real
height space, any choice of a section~\( (L_1, L_2) \mapsto (Q_1, Q_2) \)
in general position gives
\begin{equation}
  \Contr_M^H(cd) = \sum_{L_1, L_2 \supset M}
  d_M^H(L_1, L_2)\Contr_M^{Q_1}(c)\Contr_M^{Q_2}(d),
  \label{e:fsplit}
\end{equation}
where~\( \Contr_M^{Q_1}(c) \) means that we first restrict the family to~\( L_1 \)
and then take the contraction there. For~\( d \), we use the same convention.
\end{lemma}

\begin{proof}
First, agreement of~the numerators on~a~wall and normalization by~the covolumes of~the root
lattices give opposite residues of~adjacent terms at~a~point in~general position, so the poles
cancel.
Multiplying the sum by~the product of~the linear forms defining the possible polar hyperplanes
gives a~holomorphic function divisible by~each equation, hence by~their product.
Thus the sum is holomorphic also at~intersections of~the possible polar hyperplanes.

For~(\ref{e:shift}), substitute the cocycle identity~\( H_P(zy) = H_P(z) + H_P(k_P(z)y) \)
into the
exponential family and apply cone inversion.
The~\( Q \)-term is then
\begin{equation*}
  v_E^{L_Q}(m_Q)\int_{\mathfrak{a}_{L_Q}^H} \Gamma'_Q(h, -H_Q(k_Qy))\,dh
    = v_E^{L_Q}(m_Q)u_Q(k_Q, y).
\end{equation*}
Formula~(\ref{e:fsplit}) follows by~splitting the product of~two~\( (H, M) \)-families, with
coefficients~\( d_M^H(L_1, L_2) \).
Its proof depends only on~the geometry of~the real height spaces, and therefore applies in~every characteristic.
For the identities used here, see~\cite[\S\S~1, 2, 6]{Ar1} and~\cite[Proposition~7.1,
Corollary~7.4, and the appendix on~convex polytopes]{Ar2}.
\end{proof}

\begin{samepage}
\begin{lemma}
Let~$E = F_v$ or~$\mathbb{A}$, let~$Q = LN_Q$ be a~parabolic subgroup of~$H$, and let~$K \subset H(E)$ be a~compact subgroup.\label{t:ct}
Suppose that~$V \subset C_c^\infty(H(E))$ consists of~functions supported in~one compact set and with a~common compact open level.
Then the functions
\begin{equation*}
  f_{Q, k}(l) = \delta_Q(l)^{1/2}\int_{N_Q(E)}f(k^{-1}lnk)\,dn, \qquad
  f \in V, \quad k \in K,
\end{equation*}
belong to~one finite-dimensional space~$W \subset C_c^\infty(L(E))$.
The operators~$V \to W$, $f \mapsto f_{Q, k}$, form a~finite set.
In particular, for every locally constant~$b:K \to \mathbb{C}$,
\[
  \int_K b(k)f_{Q, k}\,dk \in W, \qquad f \in V.
\]
\end{lemma}

\begin{proof}
Let~$C$ contain the supports of~the functions in~$V$, and let~$J$ be their common level.
Then
\begin{equation*}
  C \subset \bigsqcup_{\nu = 1}^m x_\nu J, \qquad
  V \subset \operatorname{span}\{\mathbf{1}_{x_\nu J}\}_{\nu = 1}^m, \qquad
  \dim V \leq m.
\end{equation*}
Choose a~basis~$f_1, \ldots, f_r$.

The compactness of~$C_K = \bigcup_{k \in K} kCk^{-1}$ and the isomorphism~$L \times N_Q \simeq Q$ give compact sets~$C_L \subset L(E)$ and~$C_N \subset N_Q(E)$ such that
\[
  f_i(k^{-1}lnk) \neq 0 \implies (l, n) \in C_L \times C_N.
\]
Local constancy of~$f_i$ and~$\delta_Q^{1/2}$ on~these compact sets gives a~common level~$J_L$
and a~finite partition~$K = \bigsqcup_{j = 1}^s K_j$ into clopen subsets:
\begin{equation*}
  (f_i)_{Q, k} = (f_i)_{Q, k_j} \in C_c^\infty(L(E))^{J_L}, \qquad
  k \in K_j, \quad k_j \in K_j.
\end{equation*}
Thus~$W = \operatorname{span}\{(f_i)_{Q, k_j}:1 \leq i \leq r, \ 1 \leq j \leq s\}$
and~$\dim W \leq rs$.
By~linearity, the operators~$f \mapsto f_{Q, k}$ are constant on~each~$K_j$.
Finally,
\[
  \int_K b(k)f_{Q, k}\,dk = \sum_{j = 1}^s\left(\int_{K_j}b(k)\,dk\right) f_{Q, k_j} \in W.
\]
\end{proof}
\end{samepage}

\section{Regularization of local weighted orbital integrals}\label{s:reg}

We~use the geometric data from Propositions~\ref{t:spr} and~\ref{t:ind}.
The family identities are those of~Section~\ref{s:cham}.
By Proposition~\ref{t:ind}, for~$\mathcal{O} = M \cdot u$ and~$R = MN_R$, we~have
\begin{equation}
  \mathcal{I} = \Ind_M^H\mathcal{O},
  \qquad \dim\mathcal{I} = \dim\mathcal{O} + 2\dim N_R,
\end{equation}
and~$\{\nu \in N_R:\xi\nu \in \mathcal{I}\}$
is a~nonempty open subset of~$N_R$ for every~$\xi \in \mathcal{O}$.

Let~$k = F_v$ for a~place~$v$ of~$F$, and let~$M \subset H$ be a~$k$-Levi subgroup.
Fix a~unipotent element~$u \in M(k)$, its full centralizer~$C = Z_M(u)$ in~$M$, and a~smooth
character~$\eta:H(k) \to S^1$.
We~assume~$\eta|_{C(k)} = 1$, the condition for~$\eta$ to~descend to~$C(k)\backslash H(k)$.
Let~$A$ denote the maximal~$k$-split central torus of~$M$.
We~first consider the local Arthur families on~the full local height spaces.
In~Subsection~\ref{s:places}, we~restrict them to~the corresponding global height spaces.
Heights and vector norms use logarithms to~base~$q$, where~$\mathbb{F}_q$ is the constant field
of~$F$.
The unadorned~$\log$ in~the moment estimate is natural.

\subsection{Regularizing factors}\label{s:factors}
Let~$R = MN_R$, $\xi \in \mathcal{O}$, and~$s = a\xi$, where the parameter~$a \in A$ is regular
relative to~$M$.
Given~$\nu \in N_R$, solve for $n \in N_R$ in
\begin{equation}
  n^{-1}sn = s\nu.
  \label{e:lang}
\end{equation}
A~cocharacter of~$A$ contracting~$N_R$ defines a~positive grading on~$\mathfrak{n}_R$ and a~filtration of~$N_R$ with quotients~$\mathbb{G}_a^d$.
Since the commutator raises degree, we~solve~(\ref{e:lang}) successively on~these quotients.
On~weight~$\beta$, we~invert $1 - rU$, where~$U$ is the unipotent action of~$\xi^{-1}$ and~$r = \beta(a)^{-1} \neq 1$ by~regularity of~$a$.
If~$(U - 1)^b = 0$, then
\begin{equation}
  (1 - rU)^{-1} = \sum_{j = 0}^{b - 1}\frac{r^j(U - 1)^j}{(1 - r)^{j + 1}}.
\end{equation}
Solving~(\ref{e:lang}) successively in~the coordinates of~the radical gives a~unique solution~$n_R(a, \xi; \nu)$.
We~may choose the denominators of~its coordinate functions as~products of~powers of~$\beta(a) - 1$, where~$\beta$ runs through the roots of~the action of~$A$ on~$\mathfrak{n}_R$.
Hence the solution is regular when~$\beta(a) \neq 1$ for all these roots.
The same construction applies to~$\xi \in \overline{\mathcal{O}}$.

Let~$\beta$ be a~reduced root of~$(H, A)$.
Write~$\beta = r_\beta\beta_0$, where~$\beta_0$ is a~primitive character of~$A$ and~$r_\beta \in \mathbb{Z}_{>0}$.
Put $H_\beta = Z_H(\ker\beta_0)$, and choose opposite parabolic subgroups~$P_\beta = MN_\beta$
and~$P_{-\beta} = MN_{-\beta}$ in~$H_\beta$ with common Levi subgroup~$M$.
Set
\begin{equation*}
  z = \beta_0(a), \qquad
  d_\beta(a) = \beta(a) - \beta(a)^{-1}, \qquad
  h_\beta = \ord_{z = 1}d_\beta = p^{v_p(2r_\beta)}.
\end{equation*}
Let~$\chi$ be a~rational character of~$M$ that is positive relative to~$P_\beta$ and sufficiently divisible.
Choose a~representation
$\rho_\chi:H_\beta \to \operatorname{GL}(V_\chi)$
realizing~$H_\beta/P_\beta$ as~the orbit of~the line of~highest weight~$\chi$, namely~$ke_\chi$ in~$\mathbb{P}(V_\chi)$.
At~the generic point of~$(z = 1) \times \mathcal{O} \times N_{-\beta}$,
define
\[
  q_\chi = -\min_i\ord_{z = 1}[\rho_\chi(n_{-\beta}^{-1})e_\chi]_i.
\]

\begin{lemma}
There is a~unique vector~$B_{\beta, u}$ on~the nonnegative rational root ray such that~$q_\chi = h_\beta\langle\chi, B_{\beta, u}\rangle$
for all the characters~$\chi$ under
consideration.
For fixed~$(A, \beta, P_\beta)$,
\begin{equation*}
  B_{\beta, u'} = B_{\beta, u}
    = (B_{\beta, u})_{k'} \quad (u' \in M(\bar{k}) \cdot u, \ k'/k), \qquad
  B_{-\beta, u} = -B_{\beta, u}.
\end{equation*}
\end{lemma}

\begin{proof}
By~properness of~$H_\beta/P_\beta$, the flag~$n_{-\beta}^{-1}P_\beta$ extends to~the generic
point of~$D = (z = 1)$.
In~each realization $\chi$, the lift~$n_{-\beta}^{-1}$ determines a~section of~the line bundle
and hence the value of~$q_\chi$.

Tensor products give~$q_{\chi + \psi} = q_\chi + q_\psi$.
Since~$\zeta|_{N_{-\beta}} = 1$, we~also have~$q_{\chi + \zeta} = q_\chi$ for~$\zeta \in X^*(H_\beta)$.
Extend the resulting functional~$\mathbb{Q}$-linearly to~the one-dimensional quotient~$X^*(M)_{\mathbb{Q}}/X^*(H_\beta)_{\mathbb{Q}}$.
The form~$q_\chi/h_\beta = \langle\chi, B_{\beta, u}\rangle$
then determines the root vector~$B_{\beta, u}$ uniquely.
The highest coordinate~$[\rho_\chi(n_{-\beta}^{-1})e_\chi]_{e_\chi} = 1$
implies~$q_\chi \geq 0$.

Since~$\beta_0$ is primitive, the divisor~$D = (\beta_0 = 1)$ is geometrically integral.
For~$k'/k$, we~have~$\ord_{D_{k'}}f_{k'} = \ord_D f$, whence~$(q_\chi, h_\beta, B_{\beta, u})_{k'} = (q_\chi, h_\beta, B_{\beta, u})_k$.

Over~$\bar{k}$, take a~Chevalley involution~$\iota$ that inverts the elements of~a~maximal torus
containing~$A$.
Then $\iota(M) = M$, $\iota(N_{\pm\beta}) = N_{\mp\beta}$, $\iota(a) = a^{-1}$, and~$\iota^*\chi = -\chi$.
The identity~$z^{-1} - 1 = -z^{-1}(z - 1)$ shows that the order along~$D$ is preserved.
For~$X \in \mathcal{N}(\mathfrak{m})(\bar{k})$
and associated~$\lambda$,
\begin{equation*}
  \Ad(\lambda(t))X = -X \quad (t^2 = -1) \quad \Longrightarrow \quad d\iota(X)
    \in M(\bar{k}) \cdot X
\end{equation*}
by~\cite[Proposition~5.3]{Ta}.
The Springer maps~$\sigma_M$ and~$\iota\circ\sigma_M\circ(d\iota)^{-1}$
induce the same orbit
bijection~\cite[\S~3.3]{MT}, hence~$\iota(\mathcal{O}) = \mathcal{O}$.
The definition on~the orbit gives~$B_{\beta, u'} = B_{\beta, u}$ for~$u' \in M(\bar{k}) \cdot u$.
Since~$h_{-\beta} = h_\beta$, we~obtain
$\langle - \chi, B_{-\beta, u}\rangle = \langle\chi, B_{\beta, u}\rangle$,
hence~$B_{-\beta, u} = -B_{\beta, u}$.
\end{proof}

Take~$a \in A(k)$ regular relative to~$M$ and sufficiently close to~$1$ that~$\beta(a)^2 \neq 1$ for every reduced root~$\beta$.
For $P \in \mathcal{P}^H(M)$, define
\begin{equation}
  X_P(u, a) = \frac12\sum_{\beta \in \Sigma_{\mathrm{red}}(P, A)}
  B_{\beta, u}\log_q|d_\beta(a)|_k, \qquad
  r_P(\lambda, u, a) = e^{\langle\lambda, X_P(u, a)\rangle}.
  \label{e:roots}
\end{equation}
On~the common wall, $r_P = r_{P'}$ by~(\ref{e:roots}).
By~Lemma~\ref{t:fam},
\begin{equation*}
  r_M^L(u, a) = \Contr_M^L\bigl((r_P)_{P \in \mathcal{P}^L(M)}\bigr), \qquad
  M \subseteq L.
\end{equation*}
The roots of~$N_Q$ give~$C_Q = X_{P_LN_Q} - X_{P_L}^L$
for~$Q = LN_Q \in \mathcal{P}^H(L)$.
The common factor~$e^{\langle\lambda, C_Q\rangle}$ equals~$1$ at~zero.
The contraction of~the restriction equals~$r_M^L(u, a)$ for every~$Q$.
Such a restriction is compatible with intermediate Levi factors, and~$r_M^M = 1$.
By the product formula~\cite[(17.12)]{Ar3},
\begin{equation}
  W_a(x) = \sum_{L \supset M}r_M^L(u, a)v_L^H(x) =
  \left[\sum_{P \in \mathcal{P}^H(M)}
  \frac{e^{\langle\lambda, X_P(u, a) - H_P(x)\rangle}}{\theta_P^H(\lambda)}\right]_{\lambda
    = 0}.
  \label{e:rw}
\end{equation}
The sums defining the contractions are holomorphic because the poles of adjacent terms cancel.
A common shift of the exponents does not change the contraction.
In particular, $W_a$ is invariant under left translation by~$M(k)$.

\subsection{Regular extension of the corrected vectors}
Remove from~$A$ the components of the root divisors that do not contain~$1$, obtaining an
affine open subset~$A^\circ$.
Each pair of opposite root rays gives one of the remaining reduced divisors~$D_\beta = \{a \in A^\circ :\beta_0(a) = 1\}$.
Fix $P, R \in \mathcal{P}^H(M)$.
Choose a~representation~$(\rho_\chi, V_\chi)$ of~$H$ with a~highest-weight line~$ke_\chi$ whose
stabilizer is~$P$.
Define the \emph{corrected vectors}:
\begin{equation}
  Z_{P, R, \chi}(a, \xi, \nu) =
  \left(\prod_{\substack{\beta >_P0\\\beta <_R0}}
  d_\beta(a)^{\langle\chi, B_{\beta, u}\rangle}\right)
  \rho_\chi\bigl(n_R(a, \xi; \nu)^{-1}\bigr)e_\chi.
  \label{e:vec}
\end{equation}
Choose, if~necessary, a~common tensor exponent that clears the denominators.
In~that case divide the logarithm of~each vector norm by~the tensor exponent.

\begin{lemma}\label{t:ext}
Each vector in~(\ref{e:vec}) admits a~regular extension to~$A^\circ \times \overline{\mathcal{O}} \times N_R$.
For~$\xi \in \mathcal{O}$ with~$\xi\nu \in \mathcal{I}$, its value at~$(1, \xi, \nu)$ is nonzero.
\end{lemma}

\begin{proof}
\emph{1. Computation of~the pole orders.} For each divisor~$D_\beta = D_{-\beta}$, choose the root~$\beta$ positive for~$P$.
Write $\mathcal{O}_\beta$ for the local ring of~$A^\circ$ at~the generic point of~$D_\beta$.
Separate the weight coordinates on~$N_R$ into~$w = (x_\theta)_{\theta \parallel \beta}$
and~$q = (x_\theta)_{\theta \nparallel \beta}$.
Treat each tuple as~a~group element by~setting its omitted coordinates to~zero.

For~$s = a\xi$, the change of~variables~$\Phi(q, w) = s^{-1}qswq^{-1} = \nu$ is triangular.
In~the block of~weight~$\theta_j$,
\[
  \nu_j =
  \begin{cases}
    L_jq_j + F_j(q_{<j}, w_{<j}), & \theta_j \nparallel \beta, \\
    w_j + F_j(q_{<j}, w_{<j}), & \theta_j \parallel \beta,
  \end{cases}
  \qquad L_j = (\Ad(s^{-1}) - 1)|_j.
\]

If~$\theta_j \nparallel \beta$, invertibility of~the root differences gives~$
  \det L_j \in \mathcal{O}_\beta^\times
$.
Solving block by block gives us a polynomial inverse
to~$\Phi$ over~$\mathcal{O}_\beta$, hence also modulo its maximal ideal.
The coordinates parallel to the root remain free.
Thus the map~$N_R \to N_R \cap H_\beta$,
$
  \nu \mapsto w = \pr_w\Phi^{-1}(\nu)
$,
is dominant.

Let~$n \in N_R \cap H_\beta$ solve~$n^{-1}sn = sw$.
Then~$(nq^{-1})^{-1}s(nq^{-1}) = qswq^{-1} = s\nu$.
By uniqueness in (\ref{e:lang}), $n_R = nq^{-1}$ and
$\rho_\chi(n_R^{-1}) e_\chi = \rho_\chi(q) \rho_\chi(n^{-1}) e_\chi$.
Both matrices~$\rho_\chi(q)^{\pm1}$ are integral, so each preserves the least order among the coordinates of~the vector.
If~$\beta$ is~negative for~$R$ we~have for~$n$ just the element~$n_{-\beta}$
of Subsection~\ref{s:factors}. The~calculation made there gives
\begin{equation*}
  \min_i \ord_{D_\beta}[\rho_\chi(n_R^{-1}) e_\chi]_i
  = \min_i \ord_{D_\beta}[\rho_\chi(n^{-1}) e_\chi]_i
  =
  \begin{cases}
    - h_\beta \langle \chi, B_{\beta, u} \rangle, & \beta <_R 0, \\
    0, & \beta >_R 0.
  \end{cases}
\end{equation*}
In~the second case, $N_R \cap H_\beta$ fixes~$e_\chi$.
In~both cases,
$\min_i\ord_{D_\beta}[Z_{P, R, \chi}]_i = 0$
by~(\ref{e:vec}).

\emph{2. Regular extension of~the vectors~(\ref{e:vec}).} Put~\(B = k[\overline{\mathcal{O}} \times N_R]\)
and~\(T = k[A^\circ]\).
Choose~\(d \in T\) such that a power of it~clears the~denominators.
Over~\(\Frac(B)\) the~preceding calculation and~normality of the localized
Laurent ring exclude poles. The~descent to the orbit closure uses only
\[
  (B \otimes_k T)[d^{-1}] \cap (\Frac(B) \otimes_k T) = B \otimes_k T
    = k[A^\circ \times \overline{\mathcal{O}} \times N_R].
\]
Indeed, if~\(P/d^n\) belongs to the left-hand side, the class of~\(P\) in~\(B \otimes_k(T/d^nT)\)
vanishes after localization at \(B \setminus \{0\}\).
This module is free over~\(B\), so the class is already zero.
The reverse inclusion is clear.
The identity proves regular extension to the orbit closure.

\emph{3. The value on the induced orbit.} We check over~$\bar{k}$ that~$Z_{P, R, \chi}(1, \xi, \nu) \neq 0$ when~$\xi\nu \in \mathcal{I}$.
Put
\[
  Y_P = \{(a, g, xP):x^{-1}gx \in a\overline{\mathcal{O}}N_P\}
    \subset A^\circ \times H \times H/P.
\]
The projection~$p_P:Y_P \to A^\circ \times H$ is projective.
The open part~$Y_P^\circ$, where~$x^{-1}gx \in a\mathcal{O} N_P$, is smooth, since it is a
bundle over~$H/P$ with fiber~$A^\circ \times \mathcal{O} \times N_P$.
Inversion of the Lang map gives
\begin{equation*}
  Y_R^\circ |_{A^{\mathrm{reg}}} \simeq H \times^M(A^{\mathrm{reg}} \times \mathcal{O})
    \simeq Y_P^\circ |_{A^{\mathrm{reg}}}.
\end{equation*}
For~the~reduced closure of~the~graph~$\Gamma \subset Y_R \times_{A^\circ \times H}Y_P$,
the projection~$\pi:\Gamma \to Y_R$ is proper and birational.
Let $t = (1, \xi\nu, R)$, with~$\xi \in \mathcal{O}$ and~$\xi\nu \in \mathcal{I}$.
For~$Y_{P, 1}^\circ = Y_P^\circ |_{a = 1}$,
we~have
\begin{equation*}
  \dim Y_{P, 1}^\circ = \dim(H/P) + \dim\mathcal{O} + \dim N_P = \dim\mathcal{I}.
\end{equation*}
The~fibers of~the~nonempty open inverse image of~$\mathcal{I}$ all~have equal dimension by~equivariance and~are~therefore zero-dimensional.
The finitely many boundary~$M$-orbits~$\mathcal{O}_1$ have~$H$-invariant images disjoint from~$\mathcal{I}$, since
\begin{equation*}
  \dim\bigl(H \times^P(\mathcal{O}_1N_P)\bigr) = \dim\mathcal{O}_1 + 2\dim N_P
    < \dim\mathcal{I}.
\end{equation*}
Thus~$p_P^{-1}(1, \xi\nu)$ is zero-dimensional and finite, as~is~$\pi^{-1}(t)$.
The projection~$\pi$ is finite over a~neighborhood $t \in U \subset Y_R^\circ$.
Normality of~$U$ gives~$\pi^{-1}(U) \simeq U$, and the flag~$n_R^{-1}P$ extends to~$U$.

Let~$e_0$ generate the extended line locally, with~$e_0(t) \neq 0$.
The operators~$\rho_\chi(n^{-1}) - 1$, for~$n \in N_R$, strictly raise the weights of~the cocharacter defining~$R$.
Thus some~$\ell_0 \in V_\chi^*$ satisfies
\begin{equation*}
  \ell_0\bigl(\rho_\chi(n^{-1})e_\chi\bigr) = 1 \qquad (n \in N_R).
\end{equation*}
For the pullback of~$e_0$ to~the parameter space, this gives, for~$a \in A^{\mathrm{reg}}$,
\begin{equation*}
  b = \ell_0(e_0), \qquad \rho_\chi(n_R^{-1})e_\chi = \frac{e_0}{b}.
\end{equation*}
Zeros of~$b$ lie on~the~root divisors.
For~the~factor~$c(a)$ in~(\ref{e:vec}), step~1 gives
\begin{equation*}
  \ord_{D_\beta}b = \ord_{D_\beta}c \qquad
  \text{for all }D_\beta.
\end{equation*}
Since~$\beta_0$ is~primitive, the~divisor~$D_\beta$ is~open in~$\ker\beta_0$, and~$D_\beta \times \mathcal{O} \times N_R$
is~integral.
In~the~normal local ring~$\mathscr{R}$ at~$(1, \xi, \nu)$, we~obtain
\begin{equation*}
  \operatorname{div}_{\mathscr{R}}(c/b) = 0 \quad \Longrightarrow \quad c/b
    \in \mathscr{R}^\times.
\end{equation*}
It~follows that
\begin{equation*}
  Z_{P, R, \chi} = \frac{c}{b}e_0, \qquad Z_{P, R, \chi}(1, \xi, \nu) \neq 0.
\end{equation*}
\end{proof}

Choose ultrametric norms invariant under the~compact subgroup and~normalized by~\(\|e_\chi\| = 1\).
By~the Iwasawa decomposition,
\(\|\rho_\chi(x^{-1})e_\chi\| = q^{-\langle \chi, H_P(x) \rangle}\).
Next, for~each~\(P \in \mathcal{P}^H(M)\), choose a~finite set~of~rational characters of~\(M\),
positive relative to~\(P\), whose restrictions to~\(\mathfrak{a}_M^H\) span~\((\mathfrak{a}_M^H)^*\).
The~difference between the symmetric correction involving half the~root sum~(\ref{e:roots}) and~the~correction over the~inversion set~(\ref{e:vec}) is~the common vector~\(\frac12 \sum_{\beta >_R0}B_{\beta, u} \log_q|d_\beta(a)|\).
Removing this~common shift from~(\ref{e:rw}), we~obtain
\begin{equation}
  W_a(n_R(a, \xi; \nu)k)
    = Q\bigl(\log_q\|\rho_i(k^{-1})Z_i(a, \xi, \nu)\|:i \in I\bigr), \quad \deg Q \leq
  d = \dim\mathfrak{a}_M^H,
  \label{e:poly}
\end{equation}
where~\(Q\) is~a~fixed polynomial with~real coefficients.
Indeed, put~\(\lambda = t\lambda_0\) with~\(\lambda_0\) in~general position.
Each denominator is~\(t^d\theta_P(\lambda_0)\), so~the~value of~the~holomorphic sum at~\(t = 0\) is~obtained from~the~coefficients of~\(t^d\) in the~numerators.
Thus~this~value is~a~polynomial of~degree at~most~\(d\) in~the~coordinates of~the~exponents.

\subsection{Weighted orbital integrals}
In~this~subsection, we~express the~regularized sum as~an~integral over~a~space independent of~the~regular parameter \(a \in A(k)\) in~a~sufficiently small neighborhood of~\(1\).

We~show that~the~neighborhood can~be~chosen so~that~the~full centralizer~\(Z_H(a)\) is~\(M\).
Since~$a$ and~$u$ are~the semisimple and~unipotent parts of~$au$, we~obtain~$Z_H(au) = Z_H(a) \cap Z_H(u) = Z_M(u)$.
By~condition~(\ref{e:char}), the central covering~$Z(H)^\circ \times H_{\mathrm{sc}} \to H$
has~kernel of~order prime to~$p$ and~is \'etale.
Choose an~analytic lift of~$a$ near~$1$.
A~lift $\widetilde g$ of $g \in Z_H(a)(\bar k)$ satisfies
$\widetilde g\widetilde a\widetilde g^{-1} = \widetilde a z$
for some~kernel element~$z$.
After shrinking the~neighborhood of~$1$, a~faithful representation distinguishes the
characteristic polynomials of $\widetilde a$ and $\widetilde a z$ for $z \ne 1$.
Conjugacy therefore implies~$z = 1$.
Steinberg's theorem gives connected~$Z_{Z(H)^\circ \times H_{\mathrm{sc}}}(\widetilde{a})$,
hence~$Z_H(a) = Z_H(a)^\circ = M$.

Define the \emph{weighted orbital integral with~character~$\eta$}:
\begin{equation}
  J_L^{H,\mathrm{reg},\eta}(au,f) = \Delta_M^H(a)^{1/2}
  \int_{C(k)\backslash H(k)}f(x^{-1}aux)\eta(x)v_L^H(x)\,d\dot x,\quad
  \Delta_M^H(a) = |\det(1 - \Ad(a); \mathfrak{h}/\mathfrak{m})|_k.
  \label{e:int}
\end{equation}
To~verify absolute convergence take a~parabolic subgroup~$R = MN_R$ and
a compatible maximal compact subgroup~$K$ of~measure one. Put
\[
  X_R = (C(k)\backslash M(k)) \times N_R(k) \times K, \qquad
  d\nu = d\dot m\,d\nu_R\,dk, \qquad
  \xi_m = m^{-1}um.
\]
The~derivative of the~Lang map is~block triangular, and its~diagonal blocks are~the
restrictions of $1 - \Ad((a\xi_m)^{-1})$ to the weight spaces of
$\mathfrak n_R$.
Its~Jacobian is
\begin{equation}
  j_R(a) = |\det(1 - \Ad((a\xi_m)^{-1}); \mathfrak{n}_R)|_k
  = \delta_R(a)^{-1/2}\Delta_M^H(a)^{1/2}.
  \label{e:jac}
\end{equation}
Each opposite root pair contributes~$|\beta(a)|^{-\dim\mathfrak{h}_\beta/2}$
to the~ratio
in~(\ref{e:jac}).
Since $\delta_R(a) = 1$ near~$1$, Iwasawa integration on the quotient in the order $mnk$
followed by~the Lang substitution gives, with~$\kappa_R$ from Section~\ref{s:main},
\begin{equation}
  \sum_{L \supset M}r_M^L(u,a)J_L^{H,\mathrm{reg},\eta}(au,f)
  = \kappa_R\int_{X_R}\eta(m)\eta(k)f(\Phi_a(m,\nu,k))w_a(m,\nu,k)\,d\nu,
  \label{e:space}
\end{equation}
where~$\Phi_a(m, \nu, k) = k^{-1}a\xi_m\nu k$
and~$w_a = W_a(n_R(a, \xi_m; \nu)k)$.
By~Lemma~\ref{t:char}, the character~$\eta$ is trivial on~$N_R(k)$, and the factor~$\eta(m)\eta(k)$ in~(\ref{e:space}) has modulus one.

Let~$B \subset H(k)$ be compact.
As~$a$ ranges over a~fixed sufficiently small compact neighborhood of~$1$, all sets $a^{-1}KBK$
lie in~one compact set.
The product $M \times N_R \to R$ is an isomorphism of algebraic varieties, and $R$ is closed.
Hence there are compact sets~$B_M$ and~$B_N$ such that
\[
  \Phi_a^{-1}(B) \subset E_B = \{(m,\nu,k):\xi_m \in B_M,\ \nu \in B_N,\ k \in K\},
\]
including at $a = 1$.
It remains to show that $E_B$ has finite measure and to establish measure estimates near the
orbit boundary.

Let $\Lambda = \sigma_M^{-1}$, put $X_0 = \Lambda(u)$, and choose a rational cocharacter
$\lambda$ associated with $X_0$.
Denote its graded components by $\mathfrak m(j)$, put
$P_\lambda = M_\lambda N_\lambda$,
and set
\[
  V = \bigoplus_{j \geq 2}\mathfrak m(j), \qquad
  \Omega = (M_\lambda(k) \cdot X_0) + \bigoplus_{j \geq 3}\mathfrak m(j).
\]

\noindent For $u = 1$, the point $X_0 = 0$ has mass $1$. For a $k$-rational associated cocharacter $\lambda$, \cite[Propositions 13, 34, 46]{McN} gives
\[
  C \subset P_\lambda, \qquad
  N_\lambda(k) \cdot X_0 = X_0 + \bigoplus_{j \geq 3}\mathfrak m(j)(k), \qquad
  P_\lambda(k) \cdot X_0 = \Omega.
\]
The~differential of the orbit map in~\cite[(5.1)]{McN},
$p \mapsto \Ad(p)X_0$, maps onto~$V$. Hence~$\Omega$ is~open and~every point
of it has a~neighborhood on~which one~can choose~$p$ analytically.

For the~pairing between~$\mathfrak m(-1)$ and~$\mathfrak m(1)$ choose dual bases.
Put
\[
  p_\lambda(Y) = \det\bigl(\operatorname{ad}Y:\mathfrak{m}(-1) \to \mathfrak{m}(1)\bigr), \qquad
  d\mu_\lambda(X) = |p_\lambda(X_2)|_k^{1/2}\,dX,
\]
where an~empty determinant has value~$1$.
By~\cite[Proposition 47]{McN}, the factor~$|p_\lambda|_k^{1/2}$ transforms by~the absolute
value of~the determinant on~$\mathfrak{m}(1)$.
On~multiplying by~the Jacobian on~\( V \) one obtains~\( \delta_{P_\lambda} \).
The unipotent radical fixes~\( X_2 \) and preserves~\( dX \).
Now the quotient density on~\( C(k)\backslash P_\lambda(k) \simeq \Omega \)
acquires under right
translation by~\( g^{-1} \) the very same factor~\( \delta_{P_\lambda}(g) \), so that the ratio of~these densities is constant by~transitivity.
Applying Iwasawa integration to~\( M(k)=P_\lambda(k)K_0 \), with~\( \vol(K_0)=1 \),
gives
\begin{equation}
  \int_{C(k)\backslash M(k)} F(m^{-1}um)\,d\dot{m}
=c_u\int_{K_0}\int_\Omega F(\kappa^{-1}\Lambda^{-1}(X)\kappa)\,d\mu_\lambda(X)\,d\kappa.
  \label{e:meas}
\end{equation}
The constant~$c_u > 0$ depends on~the choice of~measures~\cite[Propositions 46--47 and the proof of~Theorem 45]{McN}.
This equality of~measures gives~(\ref{e:meas}) for every nonnegative Borel function~$F$.

In~the integral~(\ref{e:meas}), the condition~$\kappa^{-1}\Lambda^{-1}(X)\kappa \in B_M$
confines~$X \in \Omega$ to a~compact parallelepiped $B_V \subset V(k)$, since~$K_0$ and~$B_M$
are compact and~$\Lambda$ is continuous.
The density~$|p_\lambda(X_2)|_k^{1/2}$ is bounded there.
By~(\ref{e:meas}), we~obtain~$\nu(E_B) < \infty$.
For fixed regular~$a$, the elements~$n_R(a, \xi_m; \nu)k$, for~$(m, \nu, k) \in E_B$, lie in a
compact set.
By~left~$M(k)$-invariance, the values~$v_L^H(mn_R(a, \xi_m; \nu)k)$
agree there with~$v_L^H(n_R(a, \xi_m; \nu)k)$ and are bounded.
After the change of~variables with Jacobian~(\ref{e:jac}), the integral of~the absolute value
in~(\ref{e:int}) is at most~$C_{a, f}\nu(E_B) < \infty$.

\subsection{Convergence of the weights \texorpdfstring{$w_a$}{w-a}}

\begin{lemma}\label{t:sub}
Let~\(0 \neq P \in k[x_1, \ldots, x_b]^n\),
\(\deg P \leq D\), and~\(b, D \geq 1\).
With~\(\vol (\mathfrak{o}_k^b) = 1\), we~have
\begin{equation*}
  \vol\lbrace x \in \mathfrak{o}_k^b:\Vert P(x)\Vert \leq t\Vert P\Vert_{\mathrm{coeff}}\rbrace
    \leq \min\lbrace1, bD\,t^{1/(bD)}\rbrace, \qquad
  0 < t \leq 1.
\end{equation*}
For~a~fixed compact parallelepiped the~bound~\(\vol\lbrace\Vert P\Vert \leq t\rbrace \leq Ct^\alpha\),
\(\alpha > 0\), holds uniformly as~\(P\) varies over a compact subset of~this
space of~nonzero polynomials, with its~coefficient topology.
\end{lemma}

\begin{proof}
Take one~coefficient of~largest modulus, keep the~corresponding scalar
polynomial and~divide by the chosen coefficient. For~\(b = 1\) let~\(r = t^{1/D}\).
Suppose~\(\vol \lbrace\vert P\vert \leq t \rbrace > Dr\). There are~then
\(D + 1\) points~\(x_i\) in the~set with~\(\vert x_i - x_j\vert > r\) if~\(i \neq j\).
In~fact, removing a~ball of~radius~\(r\) about a~point chosen costs at most~\(r\)
in~measure. This is~impossible, since interpolation at~these points gives
\begin{equation*}
  1 = \Vert P\Vert_{\mathrm{coeff}}
    \leq \max_i\left (\frac{\vert P(x_i)\vert}{\prod_{j \neq i}\vert x_i - x_j\vert}\right) < 1.
\end{equation*}
For~\(b > 1\) one~of the~coefficients~\(P_j(x')\) has~norm~\(1\) in the
expansion in~\(x_b\). Estimate the~part where~\(\vert P_j\vert \leq \delta\)
by induction and the~other~part fiberwise by the~preceding~argument.
Putting~\(\delta = t^{(b - 1)/b}\) gives, by~Fubini,
\[
  \vol\lbrace\vert P\vert \leq t\rbrace
    \leq (b - 1)D\delta^{1/((b - 1)D)} + D(t/\delta)^{1/D} = bDt^{1/(bD)}.
\]
On a~parallelepiped use an~invertible affine~substitution.
Compactness of~the~transformed~family of~nonzero polynomials gives~\(\inf\|P\|_{\mathrm{coeff}} > 0\).
\end{proof}

Put~\(U_i(a, x) = \rho_i(k^{-1}) Z_i(a, \xi_m, \nu)\),
with~\(x = (m, \nu, k)\) and~\(\xi_m = \kappa^{-1} \Lambda^{-1}(X) \kappa\)
in~(\ref{e:meas}).
Density of~\(P_\lambda \cdot X_0\) gives~\(V \subset \overline{M \cdot X_0}\) and~\(\Lambda^{-1}(V) \subset \overline{\mathcal{O}}\).
Lemma~\ref{t:ext} bounds the degree of~\(U_i\) in~\((X, \nu)\) and~gives regularity of~its~coefficients near~\(1\).
At~\(a = 1\), for~any \((\kappa, k) \in K_0 \times K\) and~\(X \in \Omega\), the~open~induction set~in~\(N_R \simeq \mathbb{A}_k^{\dim N_R}\)
has~a~\(k\)-point~\(\nu\), since~\(k\) is~infinite.
At this~point, all~\(U_i \neq 0\) by~Lemma~\ref{t:ext}.
Thus, even at~\(a = 1\), none of the polynomials in~\((X, \nu)\) vanishes identically.
By~compactness of~\(K_0 \times K\) and~continuity of the~coefficients we~have
\(\|U_i\|_{\mathrm{coeff}} \geq c > 0\) in a common neighborhood of~\(1\).

For~\(s_i = \|U_i\|/B_i\), with~\(B_i \ge \max(1, \sup\|U_i\|)\) on the compact sets,
we claim the following uniform estimate near~\(1\).
\begin{equation}
  \nu\{x \in E_B:\min_i s_i(a, x) \leq t\} \leq Ct^\alpha, \qquad 0 < t \leq 1.
  \label{e:sub}
\end{equation}
By Lemma~\ref{t:sub}, each inequality \(\|U_i\|\le tB_i\) contributes~\(O(t^\alpha)\).
We may therefore sum the resulting bounds over \(i\) and integrate in both compact variables with the bounded density in~(\ref{e:meas}).

For~\(T_a = -\log \min_i s_i\), we~have~\(\nu \lbrace T_a > s \rbrace \leq Ce^{-\alpha s}\).
On~a~measurable set~\(E \subset E_B\) of~measure~\(m \in (0, 1]\), integrate over level sets,
splitting at~\(s = \alpha^{-1}\log(C/m)\), where~\(C \ge 1\) and~\(1 \le r < \infty\).
Then
\begin{equation}
  \sup_a\int_E(1 + T_a)^r\,d\nu
  \leq m + \int_0^\infty r(1 + s)^{r - 1}\min (m, Ce^{-\alpha s})\,ds
  \leq C_r m(1 + \vert\log m\vert)^r.
\end{equation}
The~tail bounds every moment.
By~(\ref{e:poly}), it~also bounds all~finite~\(L^r\) norms of~the~weights.
In~particular, the weights are~uniformly integrable.

By~Lemma~\ref{t:ext},
\(\varepsilon(a) = \max_i B_i^{-1} \sup_{E_B} \Vert U_i(a) - U_i(1) \Vert\)
tends to~zero.
When~\(\min_i s_i(1, x) > 2 \varepsilon(a)\),
the ultrametric property gives~\(w_a = w_1\).
On the complement, (\ref{e:sub}) and the Cauchy--Schwarz inequality give
\begin{equation}
  \Vert w_a - w_1 \Vert_{L^1(E_B)} \leq C_B \varepsilon(a)^{\alpha/2} \longrightarrow 0.
  \label{e:lim}
\end{equation}

\subsection{The singular limit}

\begin{theorem}\label{t:sing}
Fix an~admissible~$u \in M(k)$ and a smooth unitary character~$\eta:H(k) \to S^1$
such that~$\eta|_{Z_M(u)(k)} = 1$. For~each~$f \in C_c^\infty(H(k))$, consider the~full sum
in~(\ref{e:space}). As~$a \to 1$
through~$M$-regular elements of~$A(k)$, this sum has~the~unique limit
\[
  J_M^{H,\eta}(u,f) = \kappa_R\int_{X_R}\eta(m)\eta(k)f(k^{-1}\xi_m\nu k)w_1(m,\nu,k)\,d\nu.
\]

If~$\supp f \subset B$, both~$J_M^{H, \eta}(u, f)$ and the sum
in~(\ref{e:space}) for~regular~$a$ sufficiently close to~$1$ are~bounded
in absolute value by~$C_{u, B}\|f\|_\infty$.
For~given~$u$ and~$\eta$, the~map~$f \mapsto J_M^{H, \eta}(u, f)$ is a~locally
finite complex Radon measure. Its~total variation is~concentrated
on~$\mathcal I(k)$ and~vanishes on the~lower-dimensional geometric boundary.
When~$M = H$ we~recover the ordinary orbital $\eta$-integral
over~$Z_H(u)(k)\backslash H(k)$.
\end{theorem}

\begin{proof}
The uniform convergence~$\Phi_a \to \Phi_1$ on~$E_B$, a common compact set containing the
images, and the local constancy of~$f$ imply that~$f \circ \Phi_a = f \circ \Phi_1$
on~$E_B$
for~$a$ close to~$1$.
By~(\ref{e:lim}) and~$|\eta(m)\eta(k)| = 1$,
\begin{equation*}
  \|f(\Phi_a)w_a - f(\Phi_1)w_1\|_{L^1(X_R)}
    \leq \|f\|_\infty\|w_a - w_1\|_{L^1(E_B)} \longrightarrow 0.
\end{equation*}
The uniform~$L^1$ bounds for the weights give~$|J_M^{H, \eta}(u, f)| \leq C_{u, B}\|f\|_\infty$,
$\supp f \subset B$,
independently of the level of $f$.

For compact open subsets~$B \subset H(k)$, the measures
\begin{equation*}
  \mu_B = (\Phi_1)_*\bigl(\mathbf{1}_{\Phi_1^{-1}(B)}\kappa_R\eta(m)\eta(k)w_1\,d\nu\bigr)
\end{equation*}
are finite, since~$\Phi_1^{-1}(B) \subset E_B$ and~$w_1 \in L^1(E_B)$.
They are compatible and define the limiting functional as a Radon measure~$\mu$: the space~$H(k)$ is locally compact and second countable.
Moreover,
$|\mu| \leq (\Phi_1)_*(\kappa_R|w_1|\,d\nu)$.

For every~$\xi_m$, there is a nonzero polynomial~$p_{\xi_m}$ such that~$\{\nu \in N_R(k):\xi_m\nu \notin \mathcal I(k)\} \subset \{p_{\xi_m} = 0\}$.
Lemma \ref{t:sub}, a~countable covering by~parallelepipeds, and Fubini's theorem on~$E_B$ give
\[
  \Phi_1(x) \in \mathcal I(k) \quad \text{almost everywhere}, \qquad
  |\mu|\bigl(H(k) \setminus \mathcal I(k)\bigr) = 0.
\]
The limit of~the left-hand side of~(\ref{e:space}) determines~$\mu$ independently of~$R$ and of~its representation on~$X_R$.

For~$M = H$, we~have~$N_R = 1$ and~$w_1 = 1$.
Right translation~$m \mapsto mk$, the equality~$\eta(m)\eta(k) = \eta(mk)$, and
$\vol(K) = 1$ give~$\mu(f) = O_{u, \eta}^H(f)$.
\end{proof}

\subsection{Weighted orbital distributions over \texorpdfstring{$F_S$}{F-S}}\label{s:places}

\begin{corollary}\label{t:prod}
Let $M \subset H$ be $F$-Levi subgroups, and let $S$ be a set of places of $F$,
$0 < |S| < \infty$.
For the global heights, Theorem~\ref{t:sing} holds over~$F_S$, and the total variation of~the limit is concentrated on~$\prod_{v \in S}(\Ind_{M_v}^{H_v}\mathcal{O}_{u_v})(F_v)$,
where~$(M_v, H_v) = (M_{F_v}, H_{F_v})$.
\end{corollary}

\begin{proof}
Define \(R_v:\mathfrak{a}_{M, v}\to \mathfrak{a}_M\) by
\(R_v h = h|_{X^*(M)_F}\). Fix a place~\(v\). Take two adjacent chambers
and denote their common wall by~\(L\). By \(Z_{H_v}(A_M) = M_v\), only roots~\(\beta\) of~\(L\)
change sign. The corresponding factors have equal restrictions to the wall, since
\[
  R_v(B_{\beta, u_v}) \in \mathfrak{a}_M^L, \qquad
  \dim\mathfrak{a}_M^L = 1, \qquad
  \lambda|_{\mathfrak{a}_M^L}
    = 0\  \Longrightarrow \ \langle R_v^*\lambda, B_{\beta, u_v}\rangle = 0.
\]
Thus for~\(\lambda \in\mathfrak{a}_M^*\) we multiply the local families at
\(R_v^*\lambda\) and contract by~\(\Contr_M^H\) (Lemma~\ref{t:fam}).
For~\(P \subset Q = LN_Q\) the product for~\(L\) results on omitting the common
exponential for roots of~\(N_Q\) in~(\ref{e:roots}).

Use regular \(a_v \in A_M(F_v)\), \(a_v \to 1\). The~\(Z_i\) extend regularly
and \(Z_i|_{a_v = 1}\not \equiv 0\). On~\(E = \prod_v E_{B_v}\),
\(\nu = \bigotimes_v\nu_v\) is finite. Summing~(\ref{e:sub}) over \(v \in S\), we get uniformly in~\(a\),
\begin{equation*}
  \nu\{\max_{v, i}|L_{v, i}| > t\} \ll e^{-ct} \quad (t \geq 0), \qquad
  w_a = Q\bigl((L_{v, i})_{v, i}\bigr),
\end{equation*}
\[
  \deg Q \leq \dim\mathfrak{a}_M^H \quad \Longrightarrow \quad \sup_a\|w_a\|_2 < \infty
\]
by~(\ref{e:poly}) and the moment bounds.
Let~\(D_a\) be the union of the inverse images of the exceptional sets in~(\ref{e:lim}).
Then \(\nu(D_a)\to 0\), while \(w_a = w_1\) on~\(E \setminus D_a\). Consequently
\(\|w_a - w_1\|_1 \leq (\|w_a\|_2 + \|w_1\|_2)\nu(D_a)^{1/2} \to 0\).
Fubini transfers the concentration of total variation in Theorem~\ref{t:sing}
to the product of orbits.
\end{proof}

\section{Reconstruction of the truncated integrals}\label{s:rec}
\subsection{Height sectors and the central character}\label{s:height}

Recall from~(\ref{e:deg}) that~$D_L = H_L(L(\mathbb{A}))$,
$B_L = H_L(A_L(\mathbb{A}))$, $\mathfrak{c}_L = D_L/B_L$.
Since~$X^*(L)_F$ pairs perfectly with~$X_*(A_L)$ over~$\mathbb{Q}$,
we have~$[D_L:B_L] < \infty$.

For~$L \subset M \subset N$, inclusion of centers gives~$i_{M, L}:B_M \hookrightarrow B_L$,
restriction of characters gives~$p_{L, M}:D_L \to D_M$, and
\[
  p_{L,M}i_{M,L} = \operatorname{id}_{B_M}, \qquad
  p_{M,N}p_{L,M} = p_{L,N}, \qquad
  i_{M,L}i_{N,M} = i_{N,L}.
\]
Identify~$B_M$ with its image.
The quotient~$B_L/B_M \simeq X_*(A_L/A_M)$
is free.
The sectors~$w \in \mathfrak{c}_L$ and~$z \in \mathfrak{c}_M$ correspond to the fiber
\[
  D_{L, M}(w, z) = \{h \in D_L/B_M:h \bmod B_L = w, \ p_{L, M}(h) \bmod B_M = z\}.
\]
With~$\Delta_{L, M} = p_{L, M}(B_L)/B_M$,
the compatibility of the sectors~$w$ and~$z$ is described by the well-defined map
$\vartheta_{L, M}:\mathfrak{c}_L \longrightarrow \mathfrak{c}_M/\Delta_{L, M}$.
The fiber is empty if~$\vartheta_{L, M}(w) \neq z + \Delta_{L, M}$.
A nonempty fiber is a coset of
\[
  \Lambda^0_{L, M} = \ker(B_L/B_M \longrightarrow \Delta_{L, M}), \qquad
  [B_L/B_M:\Lambda^0_{L, M}] = |\Delta_{L, M}|.
\]
Thus the covolume of the lattice~$\Lambda^0_{L, M}$ is~$|\Delta_{L, M}|\covol(B_L/B_M)$.

\begin{lemma}\label{t:fib}
There is a bijection
\[
  D_{L, N}(w, z) \longrightarrow \coprod_{v \in \mathfrak{c}_M}D_{M, N}(v, z) \times D_{L, M}(w, v),
    \qquad
  h \longmapsto (p_{L, M}h, h \bmod B_M).
\]
\end{lemma}

\begin{proof}
First construct an~isomorphism~$D_L/B_N \simeq (D_M/B_N) \times_{D_M/B_M}(D_L/B_M)$.
Let~$q \in D_M/B_N$ and~$v \in D_L/B_M$ have~the same image in~$D_M/B_M$.
Choose a~lift~$\widetilde{v} \in D_L/B_N$.
Then~$b = q - p_{L, M}\widetilde v \in B_M/B_N$,
and the element~$h = \widetilde v + i_{M, L}b$
satisfies~$p_{L, M}(h) = q$ and~$h \bmod B_M = v$.
Replacing the~lift by~$\widetilde v + i_{M, L}b_0$ replaces~$b$ by $b - b_0$ and~leaves~$h$
unchanged.
An~element of the~kernel of~both~maps lies in~$B_M/B_N$ and~has~zero image under the identity
projection onto this~group, hence is~zero.
For~fixed sectors~$w$ and~$z$, the resulting isomorphism gives the~required bijection.
\end{proof}

\textbf{Decomposition of~the~automorphic character.} Fix~a~minimal parabolic subgroup~$P_{0, H}$ and~an automorphic character~$\omega$ with~finite image,
$\omega|_{A_H(\mathbb{A})} = 1$.
To~a~standard~$L$, associate~$Q = LN_Q \supset P_{0, H}$.
Integration over the compact central quotient leaves only~terms with~$\omega|_{A_L(\mathbb{A})^1} = 1$.
For~$L \subset M$,
\[
  A_M(\mathbb{A})^1
    \subset A_L(\mathbb{A})^1 \quad \Longrightarrow \quad \omega|_{A_M(\mathbb{A})^1} = 1.
\]
Extend the resulting character of~$B_L$ to~a~finite-order character
\[
  \nu_L:D_L \to S^1, \qquad
  \nu_L(H_L(a)) = \omega(a) \quad (a \in A_L(\mathbb{A})), \qquad
  \nu_H = 1.
\]
At~the~step~$D' \subset D' + \mathbb{Z} d$, choose~$r = \ord(d \bmod D')$ and~$\nu_L(d)^r = \nu_L(rd)$.
There are~finitely many~steps because~$[D_L:B_L] < \infty$.

Put
\[
  \theta_L = \omega|_L(\nu_L \circ H_L)^{-1}, \qquad
  \chi_{L, M}(d) = \frac{\nu_L(d)}{\nu_M(p_{L, M}d)}.
\]
Then
\[
  \theta_L|_{A_L(\mathbb{A})L(F)} = 1, \qquad
  \chi_{L, M}(H_L(a)) = \frac{\omega(a)}{\omega(a)} = 1 \quad (a \in A_M(\mathbb{A})).
\]
Consequently, $\chi_{L, M}$ descends to~$D_L/B_M$.
The~definitions give, for~$L \subset M \subset N$,
\begin{equation*}
  \chi_{M, N}(p_{L, M}d)\chi_{L, M}(d) = \chi_{L, N}(d), \qquad
  \theta_M|_L = \theta_L(\chi_{L, M} \circ H_L).
\end{equation*}
If~$K$ is a~compact subgroup of~$L(\mathbb{A})$, its~image under~$H_L$ is a~compact subgroup of~$\mathfrak{a}_L$.
This subgroup is necessarily trivial. Hence~$H_L(K) = \{0\}$ and $\theta_L|_K = \omega|_K$.

\subsection{Canonical extraction}

For~each~coset of~\(\Pi\) evaluate its~polynomial in~\(T\) at~\(T_0\).
Average over~all~cosets, including those not containing~\(T_0\).

\begin{lemma}\label{t:extr}
Choose coordinates on a finite-dimensional real vector space~\(V\)
and fix a full rational lattice~\(\Pi \subset V\). Let
\[
  F(t) = \sum_{|\alpha| \leq d}t^\alpha b_\alpha(t),
\]
with bounded~\(\Pi\)-periodic coefficients~\(b_\alpha\). On a fundamental
domain subdivided into finitely many polyhedra, assume polynomiality
on the relative interior of each cell, treating faces separately.

For a full rational lattice~\(R \subset V\), put~\(G_n = (n^{-1}R)/(\Pi \cap R)\),
\(n \geq 1\). For~\(a \in V\) we have
\[
  \mathcal E_a F = \lim_{n \to \infty}\frac{1}{|G_n|}\sum_{t \in G_n}
  \sum_{|\alpha| \leq d}a^\alpha b_\alpha(t)
  = \sum_{|\alpha| \leq d}a^\alpha\int_{V/\Pi} b_\alpha(t)\,d\bar{t}.
\]
Here~\(d\bar{t}\) is~Haar~measure with~\(\int_{V/\Pi}d\bar{t} = 1\).
The~\(b_\alpha\) are~intrinsic to~\(F\). The~limit is~independent of~\(R\) and~\(\Pi\).
For polynomial~\(F\), \(\mathcal E_a F = F(a)\). For~\(x \in V_{\mathbb{Q}}\),
\(\mathcal E_a[F(t + x)] = \mathcal E_{a + x}F\).
\end{lemma}

\begin{proof}
Fix~$t_0 + \Pi$. There~$F$ agrees with~$\sum_\alpha t^\alpha b_\alpha(t_0)$.
Since a full~lattice is~Zariski~dense this~determines~$b_\alpha(t_0)$,
even if~$t_0$ lies on a~face. One~may~replace two period~lattices by
their~intersection. The~averages of~$b_\alpha$ over~$G_n$ are~Riemann
sums on~$V/(R \cap \Pi)$. The~contribution of the~cells touching
the~finitely many~faces is~$O(\|b_\alpha\|_\infty/n)$, and~elsewhere we
have~continuity. Haar~probability pushes forward~to~Haar~probability
on~$V/\Pi$.

We obtain a~linear~operation, giving~$F(a)$ on~polynomials.
For~$x \in V_{\mathbb Q}$, expansion of~$(t + x)^\alpha$ gives
\[
  \mathcal E_a[F(t + x)] = \sum_{|\alpha|\leq d}
  (a + x)^\alpha\int_{V/\Pi} b_\alpha(t + x)\,d\bar t
  = \mathcal E_{a + x}F.
\]
One~must keep the same~variable in~products. For~instance,
$b(t) = \{t\}$ gives~$\mathcal E_a b = 1/2$ but~$\mathcal E_a(b^2) = 1/3 \neq 1/4$.
\end{proof}

\begin{lemma}\label{t:lsum}
Let~\( V, W \) be~real vector spaces with rational structures,
\( \xi + \Lambda \subset W \) a~full rational affine lattice and~\( \chi \) a finite-order
character of~\( \Lambda \). For~fixed rational cones~\( C_j \) put
\( g_t(h)=\sum_j e_j\mathbf{1}_{v_j(t) + C_j}(h) \), \( v_j(t)=A_jt + b_j \).
Prescribe the~indicator values on~faces and~take
\( A_j \in \operatorname{Mat}_{\dim W \times \dim V}(\mathbb{Q}) \),
\( b_j \) rational and~\( e_j \in \mathbb{C} \). If~for every~\( t \in V \) the function
\( h \mapsto g_t(h) \) has~compact support in~\( W \), then
\[
  F(t)=\sum_{\lambda \in \xi + \Lambda}\chi(\lambda - \xi)g_t(\lambda)
\]
has~the~form in~Lemma~\ref{t:extr}, with a~degree bound and a~period
lattice for the~coefficients independent of the shifts~\( b_j \).
\end{lemma}

\begin{proof}
Partitioning into cosets modulo~\( \ker\chi \) reduces the proof to~the~case~\( \chi=1 \).
Triangulate the~cones, treating the~faces separately.
For~a~closed simplicial cone~\( C=\sum_{i=1}^s\mathbb{R}_{\geq 0}u_i \),
\( u_i \in \Lambda \),
\[
  S(z, v)=\frac{\displaystyle\sum_{\lambda
    \in (\xi + \Lambda) \cap (v + P_C)}e^{\langle z, \lambda\rangle}}
  {\displaystyle\prod_{i=1}^s(1 - e^{\langle z, u_i\rangle})},
  \qquad P_C=\left\{\sum_i t_i u_i:0 \leq t_i < 1\right\}.
\]
In~lower dimension, use the~affine span~\( v + \operatorname{span} C \).
If~it~does not meet~\( \xi + \Lambda \), then~\( S=0 \).
If~\( \langle\zeta, u_i\rangle \neq 0 \) for every~\( i \), the~coefficients~\( a_r \) in~the expansion
\[
  e^{-\varepsilon\langle\zeta, v\rangle}S(\varepsilon\zeta, v)
    = \sum_{r=-s}^0 a_r(v)\varepsilon^r + O(\varepsilon)
\]
are~\( \Lambda \)-periodic.
On~a~fundamental domain, only finitely many~\(\lambda\) occur.
The~conditions~\(\lambda \in v + P_C\) are~linear, so the~\(a_r\) are~bounded and~piecewise
polynomial.
Hence
\[
  \CT_{\varepsilon=0}S(\varepsilon\zeta, v)
    = \sum_{r=0}^s a_{-r}(v)\frac{\langle\zeta, v\rangle^r}{r!}.
\]

For~a~coset~\(B\) modulo~\(\ker\chi\), denote the sums by~\(S_{j, B}\) and~put~\(\chi_B=\chi(\lambda - \xi)\), \(\lambda \in B\).
Choose~\(u_i \in \ker\chi\) on~the rays.
For
\(\Delta_u\varphi(h)=\varphi(h) - \varphi(h - u)\),
we~have~\(\prod_{i=1}^s\Delta_{u_i}\mathbf{1}_{v + C}=\mathbf{1}_{v + P_C}\).
Apply the product of the differences for all the rays. Each summand now has~compact support, so
\[
  D(z)\sum_{\lambda \in B}g_t(\lambda)e^{\langle z, \lambda\rangle}
    = D(z)\sum_j e_j S_{j, B}(z, v_j(t)), \qquad
  D(z)=\prod_u(1 - e^{\langle z, u\rangle}).
\]
Cancel~\( D \) meromorphically.
Compactness of~\( \supp g_t \) gives
\[
  F(t)=\CT_{\varepsilon
    = 0}\sum_B\chi_B\sum_j e_j S_{j, B}(\varepsilon\zeta, A_jt + b_j).
\]
It~is~enough to~take any~common period lattice~\( \Pi \) satisfying~\( A_j\Pi \subset \ker\chi \) for every index.
Both this lattice and the degree bound~\( d=\max_j\dim C_j \) are~independent of~the~translations~\( b_j \).
\end{proof}

\begin{lemma}\label{t:iter}
Let~$E, V$ be~finite-dimensional real vector spaces with rational structures.
Write~$\mathcal{C}$ for the complex-valued function class of~Lemma~\ref{t:extr}.
For~$p \in \Hom_{\mathbb{Q}}(E_{\mathbb{Q}}, V_{\mathbb{Q}})$,
$c \in V_{\mathbb{Q}}$, $a \in E$, and~$b \in V$,
\begin{equation*}
  Q \in \mathcal{C}(V)\  \Longrightarrow \  Q(p\, \cdot + c)
    \in \mathcal{C}(E), \quad \mathcal{E}_a^t[Q(pt + c)] = \mathcal{E}_{pa + c}Q \quad (pE = V),
\end{equation*}
\begin{equation*}
  F \in \mathcal{C}(E \times V)\  \Longrightarrow \ \mathcal{E}_a^t F
    \in \mathcal{C}(V), \quad \mathcal{E}_b^s\mathcal{E}_a^t F =
  \mathcal{E}_a^t\mathcal{E}_b^s F = \mathcal{E}_{(a, b)}F.
\end{equation*}
\end{lemma}

\begin{proof}
Choose a~full rational lattice~$\Pi_E$ with~$p\Pi_E \subset \Pi_V$.
Substitution into~$Q(v) = \sum_\alpha v^\alpha b_\alpha(v)$
gives
\begin{equation*}
  Q(pt + c) = \sum_\alpha(pt + c)^\alpha b_\alpha(pt + c)
    = \sum_\gamma t^\gamma\widetilde{b}_\gamma(t).
\end{equation*}
Here the~$\widetilde{b}_\gamma$ are bounded, $\Pi_E$-periodic, and piecewise polynomial.
If~$p$ is surjective, then~$(t \mapsto pt + c)_*d\bar{t} = d\bar{v}$,
whence~$\mathcal{E}_a^t[Q(pt + c)] = \mathcal{E}_{pa + c}Q$.

For~$F(t, s) = \sum_{\alpha, \beta}t^\alpha s^\beta b_{\alpha\beta}(t, s)$,
take a~period
lattice~$\Pi_1 \times \Pi_2$.
The first torus average gives
\begin{equation*}
  \mathcal{E}_a^t F(t, s) = \sum_{\alpha, \beta}a^\alpha s^\beta\bar{b}_{\alpha\beta}(s), \qquad
  \bar{b}_{\alpha\beta}(s) = \int_{E/\Pi_1}b_{\alpha\beta}(t, s)\,d\bar{t}.
\end{equation*}
Subdivide the space of~parameters~$s$ into cells so that, on~each cell, including the faces,
the domains of~integration admit a~fixed triangulation with affine vertices.
Passing to~the standard simplex gives a~polynomial in~$s$.
Thus the $\bar{b}_{\alpha\beta}$ are piecewise polynomial and, by~definition, bounded and~$\Pi_2$-periodic.
Fubini's theorem and independence of~the lattice (Lemma~\ref{t:extr}) give the conclusion.
\end{proof}

In~$
  \Gamma_Q^H(h, X) = \sum_j\epsilon_j\mathbf{1}_{A_jX + C_j}(h)
$
(Section~\ref{s:cham}), the~$C_j$ are fixed rational cones and~$\epsilon_j = \pm1$.
For each~$X$, the sum has compact support in~$h \in \mathfrak{a}_Q^H$, so Lemma~\ref{t:lsum}
applies.

\subsection{Transfer operators}

For~$V_H = \mathfrak{a}_0^H$, choose compatible rational projections~$
  \pi^L:V_H \twoheadrightarrow \mathfrak{a}_0^L
$.
Put
\[
  U^L = \pi^LU, \qquad
  T_{0, L} = \pi^LT_{0, H}, \qquad
  U_Q = \pr_Q U \in \mathfrak{a}_{L_Q}^H.
\]
Evaluate the chamber functions at~$U_Q$.
Vectors indexed by~$(L, w)$ are written in~bold, and operators are denoted by~$\mathsf{T}, A$.
For~$
  \boldsymbol{\Phi}(U)_{L, w} = \Phi_{L, S}^{\theta_L}(U^L, w; \cdot)
$
from~(\ref{e:trunc}),
Lemma~\ref{t:iter} gives
\[
  \bigl(\mathcal{E}_{T_{0, H}}^U\boldsymbol{\Phi}(U)\bigr)_{L, w}
    = \mathcal{E}_{T_{0, L}}^{U^L}\Phi_{L, S}^{\theta_L}(U^L, w; \cdot).
\]
Fix~$L \subset M$ and a standard~$Q = LN_Q \subset M$. For~$
  f \in C_c^\infty(M(\mathbb{A}))
$ define
\[
  (\CT_Q^{M, \theta_M}f)(l)
    = \iota_Q^M(\mathbb{A})\delta_Q(l)^{1/2}\int_{K_M}\int_{N_Q(\mathbb{A})}
    \theta_M(k)f(k^{-1}lnk)\,dn\,dk.
\]
Take~$P \subset Q$,~$R = P \cap L$. We have
\[
  N_P = N_RN_Q, \qquad
  \delta_P|_{M_P} = (\delta_R\delta_Q)|_{M_P}, \qquad
  \iota_P^M(\mathbb{A}) = \iota_Q^M(\mathbb{A})\iota_R^L(\mathbb{A}).
\]
The relations
\[
  n'_Q = an_Qa^{-1}, \quad k = ab, \quad (a, b) \in K_L \times K_M, \qquad
  \delta_Q(a) = 1, \quad \theta_L(a)\theta_M(b) = \theta_M(k), \quad \int_{K_L}da = 1
\]
reduce the iterated constant term to
\[
  \CT_R^{L, \theta_L} \circ \CT_Q^{M, \theta_M}
    = \CT_P^{M, \theta_M}.
\]
Compact support justifies Fubini's theorem. Suppose the functional~$F_{L, w}$ satisfies
\[
  F_{L, w}\bigl(g(k^{-1}(\cdot)k)\bigr) = \theta_L(k)^{-1}F_{L, w}(g), \qquad
  g \in C_c^\infty(L(\mathbb{A})), \quad k \in K_L.
\]

For~$U, X \in V_H$ write~$
  \mathsf{T}_{(M, z), (L, w)}(U, X) = 0
$ if~$L \not \subseteq M$. For~$L \subseteq M$ define
\[
  \mathsf{T}_{(M, z), (L, w)}(U, X)F_{L, w}
  = \kappa_{L/M}\sum_{h \in D_{L, M}(w, z)}\chi_{L, M}(h)\Gamma_Q^M(h - X, U - X)
  \bigl(F_{L, w} \circ \CT_Q^{M, \theta_M}\bigr).
\]
The sum is finite, with both arguments of~$\Gamma_Q^M$ projected onto~$\mathfrak{a}_L^M$.
Along~$L \subset M \subset N$,~$
  \kappa_{L/N} = \kappa_{L/M}\kappa_{M/N}
$ (Section~\ref{s:main} gives~$\kappa_{L/M} = 1$).

\begin{lemma}\label{t:comp}
Relative to Levi inclusion,~$\mathsf{T}$ is triangular with ones on the diagonal, and~$
  \mathsf{T}(U, X)\mathsf{T}(X, Y) = \mathsf{T}(U, Y)
$.
\end{lemma}

\begin{proof}
When~\(L = M\), the equality~\(
  \#D_{L, L}(w, z) = \mathbf{1}_{\{w = z\}}
\) and covariance, which gives~\(
  F_{L, w} \circ \CT_L^{L, \theta_L} = F_{L, w}
\), settle the diagonal.
For fixed~\(h\) we have~\(b_X = t_X^{-1}\) by cone inversion, where
\[
  t_X(P, Q) = \tau_P^Q(h - X), \qquad
  b_X(P, Q) = (-1)^{\dim\mathfrak{a}_P^Q}\widehat{\tau}_P^Q(h - X).
\]
Hence~\(g(U, X) = t_X b_U\) has entries~\(
  g(U, X)_{P, Q} = \Gamma_P^Q(h - X, U - X)
\) and satisfies~\(
  g(X, Y)g(U, X) = t_Y(b_Xt_X)b_U = g(U, Y)
\).
Lemma~\ref{t:fib} identifies the fibers in~the composition.
On~these fibers,
\(
  \chi_{M, N}(p_{L, M}h)\chi_{L, M}(h) = \chi_{L, N}(h)
\),
and both the normalizations and constant terms are transitive.
The larger group indexes the row of~\(\mathsf{T}\), so transposing gives~\(\mathsf{T}(U, X)\mathsf{T}(X, Y) = \mathsf{T}(U, Y)\).
\end{proof}

\subsection{Continuation and reconstruction}\label{s:cont}
We~obtain a~relation for the integrals~(\ref{e:trunc}) by~integrating the kernel identity~(\ref{e:ker}).
In~all sums, $P \supset P_{0, H}$.
For $P = M_P N_P$, put
\[
  K_P^H(f; x) = \sum_{u \in \mathcal{U}(M_P)(F)}\int_{N_P(\mathbb{A})} f(x^{-1}unx)\,dn.
\]
Partial truncation along a~standard~$Q \subset H$ gives
\[
  k_Q^X(f; x)
    = \sum_{P \subset Q}(-1)^{\dim\mathfrak{a}_P^Q}
    \sum_{\delta
    \in P(F)\backslash Q(F)} \widehat{\tau}_P^Q(H_P(\delta x) - X_P)K_P^H(f; \delta x).
\]
Full truncation corresponds to~$(Q, X) = (H, U)$.
For representatives~$\delta \in P(F) \backslash Q(F)$ and~$\gamma \in Q(F) \backslash H(F)$, the
products~$\delta\gamma$ run through~$P(F)\backslash H(F)$ exactly once.
The chamber identity of~Section~\ref{s:cham} gives
\begin{equation*}
  k_H^U(f; x) = \sum_Q\sum_{\delta \in Q(F)\backslash H(F)}
  \Gamma_Q^H(H_Q(\delta x) - X_Q, U_Q - X_Q)k_Q^X(f; \delta x).
  \tag{K}\label{e:ker}
\end{equation*}
Indeed, after substituting~$k_Q^X$, the coefficient of~$K_P^H(f; \gamma x)$, where~$\gamma \in P(F)\backslash H(F)$ and~$h = H_P(\gamma x)$, is
\begin{equation*}
  \sum_{P \subset Q \subset H}(-1)^{\dim\mathfrak{a}_P^Q} \widehat{\tau}_P^Q(h - X)\Gamma_Q^H(h - X,
    U - X) = (-1)^{\dim\mathfrak{a}_P^H}\widehat{\tau}_P^H(h - U).
\end{equation*}
This is the coefficient of~the same term in~$k_H^U$.

By~\cite[\S\,5.2--5.3]{Le}, for sufficiently regular~$T$ we~have~$k_H^T(f; \cdot) \in L^1([H])$.
This also holds in~Levi subgroups for the constant terms of~test functions.
The character~$\omega$ and the sector indicator do not increase the absolute value of~the integrand.
Define the \emph{truncated integrals}
\begin{equation}
  \Phi_{H, S}^\omega(T, z; f_S) = \int_{[H]}\omega(x)\mathbf{1}_{H_H(x) \bmod B_H = z}
  k_H^T(f_S \otimes \mathbf{1}_{K_H^S}; x)\,dx.
  \label{e:trunc}
\end{equation}

\begin {theorem}\label {t:rec}
For each standard~$L \subseteq H$ with~$\omega|_{A_L (\mathbb {A})^1} = 1$
and~$w \in \mathfrak {c}_L$, the integrals~(\ref {e:trunc}) extend uniquely
to rational~$T \in V_H$ in the class of Lemma~\ref {t:extr}. For these continuations put
\begin {equation*}
  J_{L, S}^{\theta _L}(w; g)
    = \mathcal {E}_{T_{0, L}}^{T^L}\Phi _{L, S}^{\theta _L}(T^L, w; g), \quad
  J_{H, S}^\omega (f_S) =
  \sum _{z \in \mathfrak {c}_H} J_{H, S}^\omega (z; f_S), \quad
  \mathbf {J} = \bigl (J_{L, S}^{\theta _L}(w; \cdot)\bigr)_{L, w}.
\end {equation*}
Let~$r$ be the greatest length of a strict Levi chain.
For rational~$X, T \in V_H$ put~$A(X) = \mathcal{E}_{T_{0, H}}^U\mathsf{T}(U, X)$,
$N_X = A(X) - I$. Then
\[
  N_X^{r + 1} = 0, \qquad
  A(X)^{-1} = \sum_{j = 0}^r(-N_X)^j, \qquad
  \mathbf\Phi(T) = \mathsf T(T, X) A(X)^{-1}\mathbf J.
\]
\end{theorem}

\begin{proof}
Multiply~(\ref{e:ker}) by~$\omega(x)\mathbf{1}_{H_H(x) \bmod B_H = z}$
and integrate both sides
over~$[H]$.
For~$Q = MN_Q$, unfolding the sum over $\delta \in Q(F)\backslash H(F)$ replaces the integral
over~$[H]$ by~an~integral over~$A_H(\mathbb{A})Q(F)\backslash H(\mathbb{A})$.
Then apply the Iwasawa decomposition~$x = nmk$.

By~Lemma~\ref{t:char}, the character~$\omega$ is trivial on~$N_Q(\mathbb{A})$.
For~$P \subset Q$, put~$R = P \cap M$.
The decomposition $N_P = N_RN_Q$ and the substitution~$n_Q = mn'_Qm^{-1}$ give
\begin{equation*}
  K_P^H(f; mk) = \delta_Q(m)K_R^M(f_{Q, k}; m), \qquad
  f_{Q, k}(l) = \delta_Q(l)^{1/2}\int_{N_Q(\mathbb{A})} f(k^{-1}lnk)\,dn.
\end{equation*}
On~unipotent elements, $\delta_Q^{1/2} = 1$.
Substituting~$R = P \cap M$,
$P(F) \backslash Q(F) \simeq R(F) \backslash M(F)$,
and~$X^M = \pi^M X$, we obtain
\[
  k_Q^X(f; mk) = \delta_Q(m)k_M^{X^M}(f_{Q, k}; m).
\]
The Iwasawa density cancels~$\delta_Q(m)$; using~$\vol(N_Q(F)\backslash N_Q(\mathbb{A})) = 1$
gives
\[
  \iota_Q\int_{K_H}\omega(k)f_{Q, k}\,dk = \CT_Q^{H, \omega} f.
\]
Under the projection
\[
  A_H(\mathbb A)M(F)\backslash M(\mathbb A) \longrightarrow A_M(\mathbb A)M(F)\backslash
    M(\mathbb A)=[M],
\]
the kernel~$k_M^{X^M}$ is centrally invariant, and the central variable enters~$\Gamma_Q^H$
only through its degree in~$B_M/B_H$.
The integral over the compact kernel is~$0$ if~$\omega|_{A_M(\mathbb A)^1} \neq 1$,
and~$\kappa_{M/H}$ otherwise.
Thus, when~$\omega|_{A_M(\mathbb A)^1}=1$,
the degrees in~the~fiber occur exactly once, with
\[
  h=H_M(m) \bmod B_H \in D_{M,H}(w,z),\quad
  \omega(m)=\theta_M(m)\nu_M(h)=\theta_M(m)\chi_{M,H}(h).
\]
For~fixed support and~level, Lemma~\ref{t:ct} gives
\[
  f_{Q, k} = \sum_{j = 1}^N c_j(k)g_j, \qquad \sup_{k \in K_H}|c_j(k)| < \infty.
\]
There are~finitely many~heights and~finitely many test~functions~$g_j$, each with an~absolutely
convergent~integral.
Fubini's theorem applies. For sufficiently regular~\(U, X\), assembling the Levi
identities into one matrix equation gives~\(\mathbf{\Phi}(U) = \mathsf{T}(U, X)\mathbf{\Phi}(X)\).
Keep~\(C_j, A_j, \Lambda, \ker \chi\) fixed. A change in the level of~\(f\) affects the test functions,
and a change in~\(X\) shifts the cones. By Lemma~\ref{t:lsum} neither changes
the period or the degree bound. Under~\(x \mapsto xk\), \(k \in K_L\), both sector and truncation
stay fixed. Only the character contributes the factor~\(\theta_L(k)^{-1}\).

Choose a sufficiently regular~\(X_0 \in V_{\mathbb Q}\).
By Lemma~\ref{t:lsum}, \(\mathsf T(U, X_0)\mathbf{\Phi}(X_0)\)
continues the integrals in the prescribed class.
For uniqueness take a common period~\(v\) in the open positive chamber.
For each rational~\(u\) the difference between two continuations at~\(u+nv\) is polynomial
in~\(n\). It vanishes for every sufficiently large integer~\(n\) and hence at zero. Extracting the continuation at~\(T_{0, H}\) gives
\(\mathbf J = A(X_0)\mathbf{\Phi}(X_0)\).

Lemma~\ref{t:comp} gives~\((N_X)_{(M, z),(L, w)} = 0\) unless~\(L\subsetneq M\).
Thus~\((N_X)^j\) involves strict~chains~\(L_0\subsetneq\cdots\subsetneq L_j\)
of length~\(j\), proving~\(N_X^{r + 1} = 0\) and the inverse~formula.
In Lemma~\ref{t:comp} use
$\mathcal E^U_{T_{0,H}}[\mathsf T(U,X)\mathsf T(X,Y)]=A(X)\mathsf T(X,Y)$,
since~$\mathsf T(X,Y)$ is constant in~$U$. Thus
\[
  A(X)\mathsf T(X, Y) = A(Y), \qquad
  \mathsf T(U, X)A(X)^{-1} = \mathsf T(U, Y)A(Y)^{-1}.
\]
Put~$Y = X_0$ and use the identity~$A(X_0)^{-1}\mathbf J = \mathbf{\Phi}(X_0)$.
\end{proof}

\section{Algebraic localization}\label{s:loc}
Let~$Z \subset \mathcal U(H)$ be a closed union of geometric orbits defined over~$F$.
We bound both the truncation remainder, allowing for the growth in level,
and the contribution off~$Z$ (Propositions~\ref{t:rem} and~\ref{t:out}).
The bounds at~$T = n\xi + O(1)$ will suffice by the uniformity in period
and degree of Subsection~\ref{s:per} and the interpolation of Lemma~\ref{t:interp}.

To~apply the Poisson formula, choose compatible~$A_M$-equivariant polynomial coordinates~$j_N\colon \Lie(N) \xrightarrow{\sim} N$
from Proposition~\ref{t:spr}, where~$P = MN$.
We~use self-dual Haar measures for the Fourier transform.
Put~$V = \mathfrak{a}_0^H$ and fix a~smooth automorphic character~$\eta$ trivial on~$A_H(\mathbb{A})$.
By~Lemma~\ref{t:char}, $\eta$ is unitary and~$\eta|_{N_P(\mathbb{A})} = 1$ for every parabolic
subgroup~$P \subset H$.

For a~geometric unipotent orbit~$Y$ with an~$F$-point, put
\begin{equation}
  K_Y(f; x) = \sum_{\gamma \in Y(F)}f(x^{-1}\gamma x),
\end{equation}
\begin{equation}
  \xi_{P, Y}(\mu) = \mathbf{1}_{\Ind_{M_P}^H(\mathcal{O}_\mu) = Y},
\end{equation}
\begin{equation}
  K_{P,Y}(f; x) = \sum_{\mu \in \mathcal U(M_P)(F)}\xi_{P,Y}(\mu)
  \int_{N_P(\mathbb A)}f(x^{-1}\mu nx)\,dn,\label{e:pk}
\end{equation}
\begin{equation}
  k_Y^T(f; x) = \sum_{P \supset P_0}(-1)^{\dim\mathfrak{a}_P^H}
  \sum_{\delta \in P(F)\backslash H(F)}
  \widehat{\tau}_P^H(H_0(\delta x) - T)K_{P, Y}(f; \delta x).
\end{equation}
The integrals~$\int_{[H]}\eta(x)k_Y^T(f; x)\,dx$
converge for sufficiently regular~$T$ by~\cite[\S\,5.2--5.3]{Le}.

\subsection{A remainder estimate accounting for the local level}\label{s:rem}
Fix a~place~$v$ and a~compact open subset~$\Omega \subset H(\mathbb{A})$.
Let
\[
  \ell_v(f) = \min\{r \geq 0:f\text{ is bi-invariant under }K_v(r)\}.
\]
The levels of~$f_n$ away from~$v$ are fixed, and
\[
  \supp f_n \subset \Omega, \qquad
  \|f_n\|_\infty \leq 1, \qquad
  \ell_v(f_n) \leq L_0 n + c.
\]
A polynomial~$P \in F_v[z_1, \ldots, z_d]$ on a compact open parallelepiped~$B \subset F_v^d$
satisfies
\[
  |P(z + t) - P(z)|_v \leq C_{B, P}\|t\|_v \qquad (z, z + t \in B).
\]
Choose an~integer~$c' \geq 0$ such that
\[
  B + \varpi_v^{c'}\mathcal{O}_v^d = B, \qquad C_{B, P}q_v^{-c'} \leq 1.
\]
Then for~$n \geq 0$, $z \in B$, and~$t \in \varpi_v^{n + c'}\mathcal{O}_v^d$,
we~have~$|P(z + t) - P(z)|_v \leq q_v^{-n}$,
and the ultrametric inequality gives
\[
  \mathbf{1}_{\{|P| \leq q_v^{-n}\}}(z + t) = \mathbf{1}_{\{|P| \leq q_v^{-n}\}}(z).
\]
On~fixed compact sets, polynomial coordinate changes and conjugations increase the depth by~$O(1)$.
The constant term for~$Q = MN$ preserves bi-invariance under~$K_v(r) \cap M(F_v)$, where~$\delta_Q = 1$.
Thus, for a fixed sequence of operations, we obtain~$\ell_v(\widetilde f_n) \le a_1n + c_1$.
The constants are uniform over parameters in~the prescribed compact sets.

\begin{lemma}\label{t:count}
Let~$E = \sum_w e_w[w]$ be a~divisor on~the smooth projective curve with function field~$F$.
Put
$\mathbb A(E) = \prod_w\varpi_w^{-e_w}\mathcal O_w$.
Consider sets
\begin{equation*}
  D_n \subset \prod_{i = 1}^d\mathbb{A}(E_{i, n}), \qquad
  \deg E_{i, n} \leq L_0 n\deg(v) + c \qquad
  (n \geq 0),
\end{equation*}
where the~$E_{i, n}$ are divisors and~$L_0 \geq 0$ and~$c$ are fixed.
For~$b \in \mathbb{A}^\times$, $|b|_{\mathbb{A}} \geq 1$, and~$k \geq 1$, we~have
\begin{equation}
  \sum_{\lambda \in F^d}\mathbf{1}_{D_n}(b\lambda) \leq Cq_v^{dL_0n}, \qquad
  \sum_{0 \neq \lambda \in F^d}\mathbf{1}_{D_n}(b\lambda)
    \leq C_k q_v^{(d + k)L_0n}|b|_{\mathbb{A}}^{-k}.
  \label{e:lat}
\end{equation}
The constants~$C, C_k$ are independent of~$n, b, E_{i, n}$.

Let~$W = \bigoplus_i Fe_i$ be a~representation of~a~split torus~$T$ with weight~$\theta_i$ on~$Fe_i$, and let~$B \subset W(\mathbb{A})$ be compact.
If~$t \in T(\mathbb{A})$ and~$|\theta_i(t)|_{\mathbb{A}} \geq \varepsilon > 0$
for all~$i$,
then
\begin{equation}
  \sum_{X \in W(F)}\mathbf{1}_B(t^{-1}X)
    \leq C_{B, \varepsilon}\prod_i|\theta_i(t)|_{\mathbb{A}}.
  \label{e:count}
\end{equation}
\end{lemma}

\begin{proof}
The condition~$b\lambda \in D_n$ implies that~$\lambda_i$ is a~section of~a~divisor of~degree
at~most~$L_0n\deg(v) + c - \log_q |b|_{\mathbb{A}}$.
The first estimate in~(\ref{e:lat}) follows from~$\ell(D) \leq \max\{0, 1 + \deg D\}$.
A~nonzero section requires~$\deg D \geq 0$, so for $\lambda \neq 0$ we~obtain~$|b|_{\mathbb{A}}^k \leq C_k q_v^{kL_0n}$.
Multiplying the first estimate by~$C_k q_v^{kL_0n}|b|_{\mathbb{A}}^{-k} \geq 1$
on~this support
gives the second.

In~(\ref{e:count}) at most~$C\max\{1, |\theta_i(t)|_{\mathbb{A}}\}$ values of the coordinate~$i$ occur.
For~$|\theta_i(t)|_{\mathbb{A}} \geq \varepsilon$ the maximum is bounded by~$\max\{1, \varepsilon^{-1}\}|\theta_i(t)|_{\mathbb{A}}$.
Multiplication over~$i$ proves~(\ref{e:count}).
\end{proof}

Choose a~Siegel set~$\mathfrak{S}$ common to all~$f_n$. Write~$d_0(T) = \min_{\alpha \in \Delta_0^H}\langle\alpha, T\rangle$ for the regularity parameter.
In the notation of~\cite[\S\,5.8]{Le}, $F^H(x, T)$ is the indicator of the set of
classes~$x \in [H]$ with a representative~$y \in \mathfrak{S}$ for which~$\langle\varpi, H_0(y) - T\rangle \leq 0$ for every~$\varpi \in \widehat{\Delta}_0^H$.

\begin{proposition}\label{t:rem}
Fix~$\epsilon_0 > 0$. There are constants~$A, b, C, t_0 > 0$ independent of~$n$ such that
whenever~$d_0(T) \geq \max\{t_0, \epsilon_0\|T\|\}$ we have
\begin{equation}
  \int_{[H]}\left|F^H(x, T)K_Y(f_n; x) - k_Y^T(f_n; x)\right|\,dx \leq Cq_v^{An}q^{-b\|T\|}.
  \label{e:rem}
\end{equation}
The bound holds with~$K_Y, k_Y^T$ replaced by~$K_H^H, k_H^T$.
For both pairs of~kernels, the factor~$\eta(x)\mathbf{1}_{\{H_H(x) \bmod B_H = z\}}$
may be inserted inside the absolute value, uniformly in~$z \in \mathfrak{c}_H$.
\end{proposition}

\begin{proof}
Fix~$Q_1 \subset Q \subsetneq R$ and a~simple root~$\alpha \in \Delta_{Q_1}^R \setminus \Delta_{Q_1}^Q$.
In~the region under consideration, the reduction of \cite[\S\,5.8]{Le} allows us, for sufficiently regular~$T$, to~restrict the rational sum in~$K_{P, Y}$ by~the condition~$\mu \in Q(F)$.
Call the restricted kernel~$A_{P, Y}$.
The threshold for this replacement is independent of~$n$, since~$\supp f_n \subset \Omega$.
Next, apply the pairing to~the kernels~$A_{P, Y}$.
The maximal standard parabolic subgroup excluding~$\alpha$ partitions the interval~$[Q, R]$
into pairs of~adjacent~$P \subset P'$ with opposite signs.
Write~$W = \Lie(N_P \cap M_{P'})$.
For~$x$ in~a~fixed compact set~$\mathcal{C} \subset H(\mathbb{A})$, the functions
\begin{equation*}
  F_{n, x}(m, X) = \int_{N_{P'}(\mathbb{A})} f_n(x^{-1}mj_W(X)u'x)\,du'
\end{equation*}
are~supported in~a~common compact set~$B_M \times B_W$ and~are~uniformly bounded, and~their
local level in~the variable~$X$ at~$v$ is at~most~$L_0 n + C_1$.
The~compact sets and~constants are~independent of~$n, x$.
Indeed, the multiplication isomorphism on~$P$ bounds all~three coordinates on~a~compact set~containing the~support.
Fourier orthogonality therefore gives, uniformly in~$x$,
\begin{equation}
  |\widehat{F}_{n, x}(\Lambda, m)| \leq C\mathbf{1}_{D_n}(\Lambda)h(m).
\end{equation}
Here~$0 \leq h \in C_c^\infty(M_P(\mathbb{A}))$,
and~$D_n$ satisfies Lemma~\ref{t:count}.
The signs~$\epsilon_P = (-1)^{\dim\mathfrak{a}_P^H}$
and~$\epsilon_{P'}$ are opposite.
In the term for~$P'$, replace~$\xi_{P', Y}(\mu\nu)$ by~$\xi_{P, Y}(\mu)$ for~$\nu \in (N_P \cap M_{P'})(F)$.
The remainder~$B_{\{P, P'\}, Y}$ contains the factor~$\epsilon_{P'}(\xi_{P', Y}(\mu\nu) - \xi_{P, Y}(\mu))$.
By~Proposition~\ref{t:ind}, it vanishes on~$\Ind_{M_P}^{M_{P'}}\mathcal{O}_\mu$.

In~the~Poisson formula on~$W$, the~zero frequency is~canceled by~the~term for~$P$.
What remains is~$\epsilon_{P'}B_{P, Y}$ from the~nonzero frequencies and~the~stated remainder.
To~estimate the~remainder, it~suffices to~use~the majorant~$|f_n(x^{-1}gx)| \leq \mathbf{1}_{\mathcal{C} \Omega \mathcal{C}^{-1}}(g) = :\Phi(g)$,
$x \in \mathcal{C}$.
For~$a \in A_{Q_1}(\mathbb{A})$ with~$\langle\beta, H_{Q_1}(a)\rangle > 0$
for~$\beta \in \Delta_{Q_1}^R$, \cite[Lemma~5.6.2(ii)]{Le} gives
\begin{equation*}
  \delta_{Q_1}(a)^{-1}|B_{\{P, P'\}, Y}(f_n; ax)| \leq Cq^{-\langle\alpha, H_{Q_1}(a)\rangle}.
\end{equation*}
In~$B_{P, Y}$, the~substitutions~$u' = au''a^{-1}$ and~$X = \Ad(a)Z$ give the~factor~$\delta_P(a)$ and~frequency~$\Ad(a)^t\Lambda$.

We~estimate the number of~nonzero frequencies.
In~the decomposition~$W = \bigoplus_\theta W_\theta$, put~$\Lambda_\theta = \Lambda|_{W_\theta}$
and take $D_n$ to~be a~product over the weights.
For~$\Lambda \neq 0$, choose a~component~$\Lambda_\theta \neq 0$.
Here we~use the second estimate in~(\ref{e:lat}) with~$b = \theta(a)$, since~$(\Ad(a)^t\Lambda)_\theta = \theta(a)\Lambda_\theta$
and~$|\theta(a)|_{\mathbb{A}} \geq q^{\langle\alpha, H_{Q_1}(a)\rangle}$.
All~other components may vanish and~require only the~first estimate.
Summing these over~\(\theta\), we~obtain for~\(d = \dim W\)
\begin{equation*}
  \sum_{\Lambda \in W^*(F) \setminus \{0\}}\mathbf{1}_{D_n}(\Ad(a)^t\Lambda)
    \leq C_kq_v^{(d + k)L_0n}q^{-k\langle\alpha, H_{Q_1}(a)\rangle}.
\end{equation*}
For~the~sum over~\(\gamma\), apply~\cite[Lemma 5.5.2]{Le} in~\(M_P\) to~\(Q_1 \cap M_P\).
It~gives
\begin{equation*}
  \delta_{Q_1}(a)^{-1}\delta_P(a)\sum_{\gamma \in \mathcal{U}(M_P)(F)} h(a^{-1}\gamma a) \leq C.
\end{equation*}
Collect the~pairs in~\(K_{Q, Y}^R = \sum_{Q \subseteq P \subseteq R}(-1)^{\dim\mathfrak{a}_P^H}A_{P, Y}\)
and~write~\(\Sigma = \Delta_{Q_1}^R \setminus \Delta_{Q_1}^Q\),
\(s = |\Sigma|\).

For~$k = 1$, the~estimate for~the~sum over pairs holds for~every~$\alpha \in \Sigma$.
The~maximum of~$\langle\alpha, H_{Q_1}(a)\rangle$ is~at least the~average over~$\Sigma$.
Hence
\begin{equation*}
  \delta_{Q_1}(a)^{-1}|K_{Q, Y}^R(f_n; ax)|
    \leq Cq_v^{An}q^{-\frac1s\sum_{\alpha \in \Sigma}\langle\alpha, H_{Q_1}(a)\rangle}.
\end{equation*}
Use~\cite[Lemma 5.7.2]{Le} with fixed~$T_1$, $d_0(T_1) > C$, and~height set~$\mathscr H(T) \subset B_{Q_1}/B_H$.
Put
\begin{equation*}
  I = \Delta_{Q_1}^Q, \qquad
  h = h^R + h_R, \qquad
  m_\alpha = \langle\alpha, h\rangle, \qquad
  B = 1 + \|T\| + \sum_{\alpha \in \Sigma}|m_\alpha|.
\end{equation*}
Parts (i), (iii), (iv) and its proof give
\begin{equation*}
  m_\alpha \geq c\|T\| - C \quad (\alpha \in \Sigma), \qquad
  0 < \langle\alpha, h\rangle\ll1 + \|T\| \quad (\alpha \in I), \qquad
  \|h^R\| \ll B,
\end{equation*}
\begin{equation*}
  \langle\gamma, h_R\rangle \leq CB, \qquad
  \langle\varpi_\gamma, h_R\rangle >
  \langle\varpi_\gamma, T\rangle - D_0 \geq - CB
  \quad (\gamma \in \Delta_R^H),
\end{equation*}
\begin{equation*}
  \varpi_\gamma = \sum_{\delta \in \Delta_R^H}a_{\gamma\delta}\delta,
  \qquad a_{\gamma\delta}\geq0, \qquad a_{\gamma\gamma} > 0,
\end{equation*}
\[
  \langle\gamma, h_R\rangle
  = \frac{\langle\varpi_\gamma, h_R\rangle-
  \sum_{\delta \neq \gamma}a_{\gamma\delta}\langle\delta, h_R\rangle}
  {a_{\gamma\gamma}}
  \geq - C'B
  \quad \Longrightarrow \quad \|h\| \ll B.
\]
Lattice counting and geometric summation give, for fixed~$e \in \mathbb{Z}_{\geq1}$ and~$D\geq0$,
\[
  m \in (e^{-1}\mathbb Z)^s, \qquad
  \#\{h \in \mathscr H(T):(\langle\alpha, h\rangle)_{\alpha \in \Sigma} = m\} \ll B^D, \qquad
  m_* = \frac{\lceil e(c\|T\| - C)\rceil}{e},
\]
\[
  q_v^{An}\sum_{h \in \mathscr H(T)}
  q^{-\frac1s\sum_{\alpha \in \Sigma}\langle\alpha, h\rangle}
  \ll q_v^{An}q^{-m_*}\sum_{j \in \mathbb Z_{\geq0}^s}
  (1 + \|T\| + |j|_1)^Dq^{-|j|_1/(es)}
\]
\[
  {} \ll q_v^{An}(1 + \|T\|)^Dq^{-c\|T\|}
  \ll q_v^{An}q^{-b\|T\|} \qquad (0 < b < c).
\]
Finally,
\[
  \#\{(Q_1, Q, R):P_0 \subseteq Q_1 \subseteq Q \subsetneq R \subseteq H\} < \infty, \qquad
  |\eta(x)\mathbf{1}_{\{H_H(x) \bmod B_H = z\}}|\leq1.
\]
\end{proof}

\subsection{Estimating the contribution outside \texorpdfstring{$Z$}{Z}}\label{s:out}
Choose generators~$q_i$ of~the ideal of~$Z$ in~$F[H]$.
At~$v$ the inequalities on the generators give a decreasing sequence of
locally constant cutoffs
\[
  \rho_n(g) = \mathbf{1}_{\{\max_i|q_i(g_v)|_v
    \leq q_v^{-n}\}}\downarrow\mathbf{1}_{Z(F_v)}(g_v).
\]
For fixed~$f$, $\ell_v(f\rho_n) \leq n + O(1)$ by Subsection~\ref{s:rem}.

\begin{lemma}\label{t:lsub}
Let~$k$ be a nonarchimedean local field. Fix a compact parallelepiped~$B \subset k^d$
and an integer~$D \geq 0$. One can choose constants~$C, \tau > 0$ uniformly for all polynomials~$0 \neq P \in k[x_1, \ldots, x_d]$
with~$\deg P \leq D$ and all~$\epsilon > 0$ so that
\[
  \vol\{x \in B:|P(x)| \leq \epsilon\}
    \leq C\min\{1, (\epsilon/\|P\|_{\mathrm{coeff}})^\tau\}.
\]
\end{lemma}

\begin{proof}
Choose an affine isomorphism~$x = \phi(u)$ from~$\mathfrak{o}_k^d$ onto~$B$.
On the finite-dimensional space of polynomials of degree at most~$D$,
the two coefficient norms~$\|P \circ \phi\|_{\mathrm{coeff}}$ and~$\|P\|_{\mathrm{coeff}}$ are equivalent.
Lemma~\ref{t:sub} thus applies to~$P \circ \phi$ with degree bound~$\max\{1, D\}$.
The volume acquires the fixed absolute Jacobian of~the substitution.
\end{proof}

\begin{lemma}\label{t:asub}
Let~$P = MN$, $\mathfrak{n} = \Lie(N)$, and let~$0 \neq E \in F[\mathfrak{n}]$ be an~$A_M$-semi-invariant polynomial.
Let
$\phi:\mathfrak{n}(\mathbb{A}) \to \mathbb{R}_{\geq 0}$
be a~bounded compactly supported
function.
Then there exist~$C, r > 0$ such that
\begin{equation}
  \delta_P(a)^{-1}
  \sum_{\substack{X \in \mathfrak{n}(F)\\0 < |E(\Ad(a^{-1})X)|_v \leq \epsilon}}
  \phi(\Ad(a^{-1})X) \leq C\epsilon^r, \qquad 0 < \epsilon \leq 1,
  \label{e:small}
\end{equation}
uniformly for~$a \in A_M(\mathbb{A})$ satisfying~$|\alpha(a)|_{\mathbb{A}} \geq c_\alpha$
for all~$\alpha \in \Delta_P$, where the~$c_\alpha > 0$ are fixed.
\end{lemma}

\begin{proof}
In~weight coordinates, choose a~compact parallelepiped~$B = \prod_w B_w \subset \mathfrak{n}(\mathbb{A})$
such that~$\phi \leq C_0\mathbf{1}_B$.
We induct on~the dimension of~the radical, for parabolic subgroups of~$H$ and its Levi
subgroups.
If~$E \in F^\times$, there can be a~contribution only when~$\epsilon \geq |E|_v$, and the assertion follows from~(\ref{e:count}).

Suppose that~$E$ is nonconstant and~$E(\Ad(a)X) = \chi(a)E(X)$.
For every contributing~$X$, we~have~$E(X) \neq 0$ and~$\Ad(a^{-1})X \in B$.
The product formula therefore gives
\begin{equation*}
  1 = \prod_w|E(X)|_w = |\chi(a)|_{\mathbb{A}}\prod_w|E(\Ad(a_w^{-1})X)|_w
    \leq C_{B, E}|\chi(a)|_{\mathbb{A}}\epsilon.
\end{equation*}
The weight~$\chi$ of~the nonconstant polynomial~$E$ is a~nonzero nonnegative combination of~roots in~$\Delta_P$.
Thus
$|\alpha(a)|_{\mathbb{A}} \geq c\epsilon^{-r_0}$
for some~$\alpha \in \Delta_P$.
Let~$P_1 = M_1N_1 \supset P$ be the maximal parabolic subgroup omitting~$\alpha$, and set
$R = P \cap M_1$.
Then
\begin{equation*}
  \mathfrak{n} = \mathfrak{n}_1 \oplus \mathfrak{n}_R, \qquad
  \mathfrak{n}_1 = \Lie N_1, \qquad
  \mathfrak{n}_R = \Lie(N \cap M_1), \qquad
  \delta_P(a) = \delta_{P_1}(a)\delta_R(a).
\end{equation*}
Every weight~$\theta$ in~$\mathfrak{n}_1$ contains~$\alpha$.
The lower bounds for the other roots give~$|\theta(a)|_{\mathbb{A}} \geq c'\epsilon^{-r_0}$.
Here we~may decrease~$r_0 > 0$ and take common constants for the finite set of~$P_1$.

Let~$B = B_1 \times B_R$ and~$0 < s < \min\{1, r_0\}$.
Set~$\mathfrak{n}_R(F)^+= \{Y \in \mathfrak{n}_R(F): E(\, \cdot + Y)|_{\mathfrak{n}_1} \not \equiv 0\}$.
For such~$Y$ and $W = \Ad(a^{-1})Y$, semi-invariance gives~$E(\, \cdot + W)|_{\mathfrak{n}_1} \not \equiv 0$.

For~$X = U + Y$, enlarge the condition~$0 < |E(U + W)|_v \leq \epsilon$ to~$|E(U + W)|_v \leq \epsilon^s$.
Write~$h_{\epsilon, W}(U) = \mathbf{1}_{B_1}(U)\mathbf{1}_{\{|E(U + W)|_v \leq \epsilon^s\}}$.
Away from~$v$, the support of~$\widehat{h}_{\epsilon, W}$ lies in~a~fixed compact set, and at~$v$ it lies in~a~ball of~radius~$C\epsilon^{-s}$ for all~$W \in B_R$.

On~the support in~the Poisson formula, a~frequency~$\Ad(a)^t\Lambda$ with~$0 \neq \Lambda \in \mathfrak{n}_1^*(F)$
would have a~nonzero coordinate~$\theta(a)\lambda$,
$\lambda \in F^\times$.
Applying the product formula to~this nonzero coordinate gives
\begin{equation*}
  c'\epsilon^{-r_0} \leq |\theta(a)|_{\mathbb{A}} = \prod_w|\theta(a_w)\lambda|_w
    \leq C\epsilon^{-s}.
\end{equation*}
Since~$s < r_0$, for small~$\epsilon$ only the zero frequency remains:
\begin{equation*}
  \delta_R(a)^{-1}\sum_{Y \in \mathfrak{n}_R(F)^+}\mathbf{1}_{B_R}(W)
  \int_{\mathfrak{n}_1(\mathbb{A})}h_{\epsilon, W}(U)\,dU, \qquad
  W = \Ad(a^{-1})Y.
\end{equation*}
Set~$E_\nu(W) = [U^\nu]E(U + W)$.
For~$Y \in \mathfrak{n}_R(F)^+$, we~have~$m = \max_\nu|E_\nu(W)|_v > 0$.
Set~$\zeta = \epsilon^{s/2}$.
If~$m \leq \zeta$, then $0 < |E_\nu(W)|_v \leq \zeta$ for some~$\nu$.
Every nonzero~$E_\nu$ is an~$A_M$-semi-invariant for~$R \subset M_1$, whose weight~$\chi_\nu$
is trivial on~$A_{M_1}$.
The projection of~$a$ lies in~a~translated positive chamber, so induction for these~$E_\nu$
gives a~total of $O(\zeta^{r_1})$.

If~$m > \zeta$, apply Lemma~\ref{t:lsub} in~the variable~$U_v$.
The volume away from~$v$ is constant.
By~(\ref{e:count}), the total contribution to~(\ref{e:small}) is bounded by
\begin{equation*}
  C\bigl(\zeta^{r_1} + (\epsilon^s/\zeta)^\tau\bigr) \ll \epsilon^r, \qquad
  \zeta = \epsilon^{s/2}, \qquad
  r = \min_{P_1}\frac{s}{2}\min\{r_1, \tau\} > 0.
\end{equation*}
For~$\epsilon \asymp 1$, (\ref{e:count}) suffices.
\end{proof}

\begin{proposition}\label{t:out}
For a~compact set~$\Omega \subset H(\mathbb{A})$ and a~compact open subgroup~$K' \subset H(\mathbb{A})$, there exist~$C, r, t_0 > 0$ and~$D \geq 0$.
For~$n \geq 0$, $d_0(T) \geq t_0$,
$f \in C_c^\infty(K'\backslash H(\mathbb{A})/K')$,
and~$\supp f \subseteq \Omega$, we~have
\begin{equation}
  \int_{[H]} F^H(x, T)
  \sum_{\gamma \in \mathcal{U}(H)(F) \setminus Z(F)}
  |f(x^{-1}\gamma x)|\rho_n(x^{-1}\gamma x)\,dx
  \leq C\|f\|_\infty q_v^{-rn}(1 + \|T\|)^D.
  \label{e:out}
\end{equation}
\end{proposition}

\begin{proof}
\textit{1. Heights.} In~the coordinates~$x = n_0m_0ak$, only~$O((1 + \|T\|)^D)$ heights remain,
with density~$\delta_{P_0}(a)^{-1}$.
On~a~sublattice of~finite index, powers of~a~uniformizer at~one place define the section.
Fixed translates of~these powers define it on~the other cosets.
Absorb a~compact set of~representatives for~$A_0(F)\backslash A_0(\mathbb{A})^1$
into~$m_0$.

The variables~$n_0, m_0, k$ range over compact sets.
The lower bounds on~$\langle\alpha, H_0(a)\rangle$, $\alpha \in \Delta_0^H$, keep~$a^{-1}n_0a$
in a compact set.
Thus~$x = ac$, where~$c = (a^{-1}n_0a)m_0k \in \mathcal{C}$,
and the compact set~$\mathcal{C}$
is independent of~$n, T$.

Put~$g = a^{-1}\gamma a$.
If~$f(c^{-1}gc) \neq 0$, then~$g \in \Omega' = \mathcal{C}\Omega\mathcal{C}^{-1}$.
Since conjugation preserves the ideal of~$Z$, there are regular coefficients such that
\[
  q_i(g) = \sum_j p_{ij}(c, g)q_j(c^{-1}gc).
\]
These coefficients satisfy~$|p_{ij}(c_v, g_v)|_v \leq C_0$
on~$\mathcal{C} \times \Omega'$.
Hence, if~$\rho_n(c^{-1}gc) = 1$, then~$\max_i|q_i(g_v)|_v \leq C_0\max_j|q_j(c_v^{-1}g_v c_v)|_v \leq C_0q_v^{-n}$.

\textit{2. Reduction to~a~sum over radicals.} Choose an~$F$-representation~$\rho$ with a~$P_0$-stable line~$Fe_\lambda$ of~strictly dominant weight~$\lambda$, using a~sufficiently high
power of~an~ample~$H$-linearized line bundle on~$H/P_0$.
For the Bruhat decomposition~$\gamma = u\dot{w}\tau$, where~$u \in N_0(F)$ and~$\tau \in P_0(F)$, we~have
\begin{equation*}
  \pr_{w\lambda}\bigl(\rho(a^{-1}\gamma a)e_\lambda\bigr)
    = (\lambda - w\lambda)(a)\lambda(\tau)\rho(\dot{w})e_\lambda.
\end{equation*}
The product formula for~$\lambda(\tau) \in F^\times$ and compactness of~the set of~$a^{-1}\gamma a$ give~$\langle\lambda - w\lambda, H_0(a)\rangle \leq C$.
Let~$J_w \subset \Delta_0^H$ be minimal with~$w \in W_{J_w}$.
Strict dominance gives~$\lambda - w\lambda = \sum_{\alpha \in J_w}m_\alpha\alpha$
with~$m_\alpha > 0$.
The lower bounds imply~$\langle\alpha, H_0(a)\rangle \ll 1$
for~$\alpha \in J_w$.
By~the Bruhat decomposition, $P = P_{J_w}$ is minimal among the standard parabolic subgroups
containing~$\gamma$.

In~the chosen section,
$a \equiv ba_P\pmod{A_0(F)A_H(\mathbb{A})}$,
where~$b$ ranges over a~compact set, $a_P \in A_{M_P}(\mathbb{A})$, and
$|\alpha(a_P)|_{\mathbb{A}} \geq c_\alpha > 0$
for~$\alpha \in \Delta_P$.
After rational conjugation of~$\gamma$, absorb~$b$ into~$c$.
Then~$\delta_{P_0}(a) \asymp \delta_P(a_P)$.
The elements~$a_P^{-1}\gamma a_P = \mu j_N(X')$
lie in~a~compact set.
Thus the rational~$\mu$ range over a~finite set, and~$X' = \Ad(a_P^{-1})X$ lies
in~a~compact parallelepiped common to~all~$a_P, n, T$.

\textit{3. The contribution outside~$Z$.} Let~$I_\mu$ be the radical ideal of~$Z_\mu = \{X \in \mathfrak{n}:\mu j_N(X) \in Z\}$.
By~$A_{M_P}$-stability, $I_\mu$ is generated by~semi-invariants~$E_j$.
If~$I_\mu = 0$, there are no points outside~$Z_\mu$.
If~$I_\mu = (1)$, take~$E_1 = 1$.
For some~$N_j \geq 1$ and~$F_{ji} \in F[\mathfrak{n}]$, we~have~$E_j^{N_j} = \sum_i F_{ji}q_i(\mu j_N(\, \cdot \,))$.
The~$F_{ji}$ are bounded on~the parallelepiped.
Thus, outside~$Z_\mu$, the cutoff gives~$0 < |E_j(X')|_v \leq C_jq_v^{-n/N_j}$
for some~$j$.
After summing over~$j$, Lemma~\ref{t:asub} bounds the normalized contribution by~$O(q_v^{-rn})$.
For small~$n$, (\ref{e:count}) applies.
Integrating over the compact sets and summing over the heights from part 1 give~(\ref{e:out}),
by~Tonelli's theorem.
\end{proof}

\subsection{A common period for the continuations}\label{s:per}
Let~$X = X(f)$ be the base point of~the cone in~Proposition~\ref{t:rem}.
For~$Q = MN_Q$, obtain~$k_{Q, Y}^X$ from~$k_Q^X$ (Subsection \ref{s:cont}) by~replacing~$K_P^H$
with~(\ref{e:pk}).
In~(\ref{e:ker}), the chamber sum multiplying~$K_{P, Y}$ equals~$(-1)^{\dim\mathfrak{a}_P^H}\widehat{\tau}_P^H(H_0 - T)$,
whence, for~$T \in V$,
\begin{equation}
  k_Y^T(f; x) = \sum_{Q \supset P_0}\sum_{\delta \in Q(F)\backslash H(F)}
  \Gamma_Q^H(H_0(\delta x) - X, T - X)\,k_{Q, Y}^X(f; \delta x).
  \label{e:ktr}
\end{equation}
For the constant term~$f_{Q, k}$ from Lemma~\ref{t:ct}, transitivity of~induction gives
\begin{equation*}
  k_{Q, Y}^X(f; mk)
    = \delta_Q(m)\sum_{\Ind_M^H Y' = Y} k_{Y'}^{M, X^M}(f_{Q, k}; m).
\end{equation*}
After cancellation of~$\delta_Q(m)$ in~the Iwasawa density, unfolding (Subsection~\ref{s:cont})
leaves~$\iota_Q\eta(k)$.

Integrate with a~measure of~mass~$1$ over the compact kernel of
\begin{equation*}
  A_H(\mathbb{A})A_M(F)\backslash A_M(\mathbb{A}) \longrightarrow B_M/B_H, \qquad
  [a] \longmapsto H_M(a) \bmod B_H.
\end{equation*}
If~the restriction of~$\eta$ is nontrivial, the result is zero.
Otherwise, as~in~Section~\ref{s:rec}, choose independently of~$f$ a finite-order extension~$\nu_M$ of~the resulting character from~$B_M/B_H$ to~$D_M/B_H$, and set
\begin{equation*}
  \theta_M(m) = \eta(m)\nu_M(H_M(m) \bmod B_H)^{-1}, \qquad
  \theta_M|_{A_M(\mathbb{A})} = 1.
\end{equation*}

On~the sector~$w \in D_M/B_M$, the central coefficient is
\begin{equation}
  \sum_{\substack{h \in D_M/B_H\\h \bmod B_M = w}}
  \nu_M(h)\Gamma_Q^H(h - X, T - X).
  \label{e:hsum}
\end{equation}
Project the arguments of~$\Gamma_Q^H$ onto~$\mathfrak{a}_M^H$.
For fixed~$z \in D_H/B_H$, add the condition~$p_{M, H}h = z$.

By~Lemma~\ref{t:ct},
\begin{equation*}
  W_{Q, n} = \operatorname{span}\{(f_n)_{Q, k}:k \in K_H\}, \qquad
  \dim W_{Q, n} < \infty.
\end{equation*}
By~\cite[Theorem 5.3.1]{Le}, choose rational~$X_n$ sufficiently regular that
\begin{equation*}
  k_H^{X_n}(f_n; \cdot), \ k_Y^{X_n}(f_n; \cdot) \in L^1([H])
  \quad (Y(F) \neq \varnothing),
\end{equation*}
\begin{equation*}
  k_{Y'}^{M, X_n^M}(g; \cdot) \in L^1([M])
  \quad \bigl(Q = MN_Q \subsetneq H, \quad g \in W_{Q, n}, \quad
  Y'(F) \neq \varnothing\bigr).
\end{equation*}
For fixed~$T, X_n$, the sum~(\ref{e:hsum}) is finite: the support of~$\Gamma_Q^H(\, \cdot \,, T - X_n)$
is bounded, while the projection of~the heights is discrete
and has finite fibers (Section~\ref{s:rec}).
Collect the sum over~$P$ in~$k_{Q, Y}^{X_n}$ before integrating.
The $Q$-terms of~(\ref{e:ktr}) are then absolutely integrable for every~$T$.

In~Lemma~\ref{t:lsum},
\begin{equation*}
  v_j(T) = A_j T + b_j(X_n), \qquad
  C_j, \ A_j, \ \Lambda, \ \ker\chi\text{ are independent of }n.
\end{equation*}
The lower-rank integrals for~$f_n, X_n$ are constant in~$T$.
By~Lemma~\ref{t:lsum}, the period~$\Pi_H$ and the degree bound $d$ are common to~all~$n$.
The continuation is independent of~$X_n$ by~uniqueness in~Theorem~\ref{t:rec}.

\subsection{Interpolation before extraction}
\begin{lemma}\label{t:interp}
Let~$\ell = \dim V$, let~$\Pi = \bigoplus_{i = 1}^\ell\mathbb{Z} e_i$
be a~full rational
lattice in~$V$, let~$\mathcal{F} = \sum_i[0, 1)e_i$, and let $\xi \in \Pi$.
Suppose that~$B_n = B_n(T)$ admits canonical extraction and agrees, on~each coset~$r + \Pi$,
$r \in V_{\mathbb{Q}}$, with a polynomial of~degree at~most~$d$.
If, for all~$n \geq 0$,
$r \in \mathcal{F} \cap V_{\mathbb{Q}}$,
and~$j_i \in \{0, \ldots, d\}$, we~have
\begin{equation}
  \left|B_n\left(n\xi + r + \sum_i j_i e_i\right)\right|
  \leq C(1 + n)^Dq_v^{-cn},
  \label{e:interp}
\end{equation}
where~$C, c > 0$ and~$D \geq 0$ are fixed, then, for every~$A \in V$,
\[
  |\mathcal{E}_A B_n| \leq C_A(1 + n)^{D + \ell d}q_v^{-cn}.
\]
\end{lemma}

\begin{proof}
Let~$P_{n, r}$ be the polynomial agreeing with~$B_n$ on~$r + \Pi$.
By~tensor-product Lagrange interpolation,
\begin{equation*}
  |P_{n, r}(A)|
    \leq C_A(1 + n)^{\ell d}\max_{0 \leq j_i \leq d}
    \left|B_n\left(n\xi + r + \sum_i j_i e_i\right)\right| \leq C_A(1 + n)^{D + \ell d}q_v^{-cn}
\end{equation*}
uniformly for~$r$ in~the bounded fundamental parallelepiped.
To~compute~$\mathcal{E}_A B_n$, take the mean of~$P_{n, r}(A)$ over the cosets at~each
refinement.
The estimate is uniform in~the coset, so it also holds in~the limit.
For~$\ell = 0$ it is the original hypothesis.
\end{proof}

\begin{theorem}\label{t:loc}
Let~$f = f_S \otimes \mathbf{1}_{K_H^S}$,
where the finite set~$S$ is chosen as~in~Section~\ref{s:main}, and let~$v \in S$.
For geometric unipotent orbits~$Y$ with~$Y(F) \neq \varnothing$, set
\begin{equation*}
  J_{Y, S}^{H, \eta}(f_S)
    = \mathcal{E}_{T_{0, H}}\left(T \longmapsto \int_{[H]} k_Y^T(f; x)\eta(x)\,dx\right), \qquad
  J_{H, S}^\eta = \sum_Y J_{Y, S}^{H, \eta}.
\end{equation*}
For the cutoffs~$\rho_n$ from Subsection~\ref{s:out},
\[
  \lim_{n \to \infty}J_{H, S}^\eta(f_S\rho_n) = \sum_{Y \subset Z}J_{Y, S}^{H, \eta}(f_S).
\]
The equality also holds when integration is over an~individual sector~$H_H(x) \bmod B_H = z$,
$z \in D_H/B_H$.
\end{theorem}

\begin{proof}
For~$\dim V = 0$ use the identity contribution.
For~$\dim V > 0$, set
\[
  B_n^{\mathrm{orig}}(T)
    = \int_{[H]}\eta(x) \left(k_H^T(f\rho_n; x) - \sum_{Y \subset Z}k_Y^T(f; x)\right)dx.
\]

Since~$\rho_n|_{Z(F_v)} = 1$, only the contribution outside~$Z$ remains in~the difference of~the kernels~$F^H K$.
For
$d_0(T) \geq \max\{t_0, \epsilon_0\|T\|\}$,
Propositions~\ref{t:rem} and~\ref{t:out} give
\begin{equation*}
  |B_n^{\mathrm{orig}}(T)|
    \leq C\|f\|_\infty(1 + \|T\|)^D \bigl(q_v^{An}q^{-b\|T\|} + q_v^{-rn} + q^{-b'\|T\|}\bigr).
\end{equation*}
Use the rational points~$X_n$ from Subsection~\ref{s:per} in~formula~(\ref{e:ktr}).
This gives continuations~$B_n$ of~the functions $B_n^{\mathrm{orig}}$ from the cone.
The coefficient period~$\Pi_H$ and degree bound~$d$ are common to~all~$B_n$.
Choose~$\xi \in \Pi_H$ inside the cone with norm large enough that
\[
  \rho = \max\{q_v^Aq^{-b\|\xi\|}, q_v^{-r}, q^{-b'\|\xi\|}\} = q_v^{-c} < 1.
\]
At~the nodes in~(\ref{e:interp}), the shift~$T - n\xi = t + \sum_i j_ie_i$ is bounded for~$t \in \mathcal F \cap V_{\mathbb Q}$
and~$0 \leq j_i \leq d$.
For large~$n$, the nodes lie in~the cone and~$\|T\| = n\|\xi\| + O(1)$.
Hence~$|B_n(T)| \ll (1 + n)^D\rho^n$, and, for these~$n$, Lemma~\ref{t:interp} gives
$|\mathcal{E}_{T_{0, H}}B_n| \ll (1 + n)^{D + \ell d}\rho^n \to 0$.
On~the sector~$H_H(x) \bmod B_H = z$, estimates~(\ref{e:rem}) and~(\ref{e:out}) give the same
limit.
\end{proof}

\section{Covariance and splitting over places}\label{s:cov}
Let~$Q = LN_Q \subset H$, where~$H$ is connected, and suppose that~$\omega$ satisfies~(\ref{e:omega}).
In~the local and adelic cases, set
\begin{equation}
  f_{Q, y}^\omega(l) = \iota_Q\int_{K_H}\omega(k)u_Q(k, y)f_{Q, k}(l)\,dk, \quad
  f_{Q, k}(l) = \delta_Q(l)^{1/2}\int_{N_Q}f(k^{-1}lnk)\,dn.
  \label{e:ct}
\end{equation}
Here $\iota_Q$ is determined by the measures chosen in Section~\ref{s:main}, and $u_Q$ is the
weight from Section~\ref{s:cham}.
Replacing~$u_Q$ by~1 gives~$f_Q^\omega$.
By~Lemma~\ref{t:char}, $\omega|_{N_Q} = 1$, so~$\omega(nmk) = \omega(m)\omega(k)$.
The unit factors outside~$S$ and~$H_{Q, v}(k_v) = 0$ give
\[
  f_{Q, y}^\omega = (f_S)_{Q, y}^{\omega_S} \otimes \mathbf{1}_{K_L^S}, \qquad
  y \in H(F_S).
\]

If the support and level of~$f$ are fixed, then, by Lemma~\ref{t:ct}, all~$f_{Q, k}$ lie in a
single finite-dimensional space $V_Q$.
For each~$y$, the weight~$\omega(k)u_Q(k, y)$ is locally constant and bounded on~$K_H$.
The integral~(\ref{e:ct}) also lies in $V_Q$.
This gives a~common level and~a~common compact set~containing the~supports of~$f_{Q, y}^\omega$.

\begin{proposition}
Let~$M \subset H$ and~$\omega_S|_{Z_M(u)(F_S)} = 1$.
For~$f^y(g) = f(ygy^{-1})$, the following identity holds:
\begin{equation}
  J_M^{H, \omega_S}(u, f^y) = \omega_S(y)
  \sum_{Q \in \mathcal{F}^H(M)}J_M^{L_Q, \omega_S|_{L_Q}}(u, f_{Q, y}^{\omega_S}).
  \label{e:lcov}
\end{equation}
\end{proposition}

\begin{proof}
We first translate the integrals at $au$, with $a\in A_M(F_S)$ regular and
sufficiently close to~$1$. These integrals converge absolutely on their respective quotients.
Changing variables by \(x=zy\) gives \(f^y(x^{-1}aux)=f(z^{-1}auz)\),
whereas \(\omega_S(x)=\omega_S(z)\omega_S(y)\).

For~\(E \supset M\), apply the product formula for families before contraction.
If~\(k_P(z)\) is the compact Iwasawa component, then~\(H_P(zy) = H_P(z) + H_P(k_P(z)y)\).
In the term~\(Q = LN_Q\), the decomposition~\(z = nmk\) gives \(H_Q(nmky) = H_L(m) + H_Q(ky)\).
The part depending on~\(H_L(m)\) gives the~\(L\)-family.
In the remaining part, put
\(b = \pr_{\mathfrak{a}_L^H} H_Q(ky)\).
By Lemma~\ref{t:fam},
\[
  u_Q(k, y) = \int_{\mathfrak{a}_L^H}\Gamma'_Q(h, -b)\,dh, \qquad
  \Gamma'_Q(h, -b)
    = \sum_{R \supset Q}(-1)^{\dim\mathfrak{a}_R^H}\tau_Q^R(h)\widehat{\tau}_R^H(h + b).
\]
The last integral is the relative contraction.
Passing to Iwasawa coordinates gives
\[
  J_E^{H, \mathrm{reg}, \omega_S}(au, f^y)
    = \omega_S(y)
    \sum_{Q \in \mathcal F^H(E)}J_E^{L_Q, \mathrm{reg}, \omega_S|_{L_Q}}(au,
    f_{Q, y}^{\omega_S}).
\]
In $N_Q(F_S)$ the change of variables cancels the relative discriminant against its Jacobian.
The factor left over is $\delta_Q(l)^{1/2}$.
The character contributes $\omega_S(m)\omega_S(k)$.
For a fixed $Q$, the sum with coefficients $r_M^E(u,a)$ is the regularized sum with limit
\[
  \lim_{a \to 1}\sum_{M \subseteq E \subseteq L_Q}
  r_M^E(u, a)J_E^{L_Q, \mathrm{reg}, \omega_S|_{L_Q}}(au, f_{Q, y}^{\omega_S})
  = J_M^{L_Q, \omega_S|_{L_Q}}(u, f_{Q, y}^{\omega_S})
\]
by the definition of regularization, Corollary \ref{t:prod}, and Lemma \ref{t:ct}.
This proves (\ref{e:lcov}).
\end{proof}

\begin{proposition}
Let \(S = S_1 \sqcup S_2\) and let \(u = (u_1,u_2)\) be a local source satisfying
\(\omega_S|_{Z_M(u)(F_S)} = 1\).
For \(f = f_1 \otimes f_2\) and any section
\((L_1,L_2) \mapsto (Q_1,Q_2)\)
from Lemma
\ref{t:fam}, we have
\begin{equation}
  J_M^{H,\omega_S}(u,f) =
  \sum_{L_1,L_2 \supset M}d_M^H(L_1,L_2)
  \prod_{i = 1}^2J_M^{L_i,\omega_{S_i}|_{L_i}}\bigl(u_i,(f_i)_{Q_i}^{\omega_{S_i}}\bigr).
  \label{e:split}
\end{equation}
Here \(Q_i \in \mathcal P^H(L_i)\), and \(d_M^H\) are defined in Section \ref{s:cham}.
\end{proposition}

\begin{proof}
For regular $a = (a_1,a_2)$, both families in (\ref{e:rw}) are products over $S_1,S_2$ on the
common height space.
Contract them by Lemma \ref{t:fam}.
Factoring the character and measures over the places gives a sum with coefficients
$d_M^H(L_1,L_2)$ of products of regularized sums in $L_i$ for the functions
$(f_i)_{Q_i}^{\omega_{S_i}}$.
By Corollary \ref{t:prod} and Lemma \ref{t:ct}, take independent limits $a_i \to 1$ and obtain
(\ref{e:split}).
Independence of (\ref{e:split}) from the section follows from independence of the left-hand
side for every regular $a$.
\end{proof}

\begin{proposition}\label{t:gcov}
For $y \in H(F_S)$, we have
\begin{equation}
  J_{H,S}^\omega(f^y) = \omega_S(y)
  \sum_{\substack{Q \in \mathcal F^H(M_0)\\\omega|_{A_{L_Q}(\mathbb A)} = 1}}
  \frac{|W_0^{L_Q}|}{|W_0^H|}
  J_{L_Q,S}^{\omega|_{L_Q}}(f_{Q,y}^{\omega_S}).
  \label{e:gcov}
\end{equation}
Here $f_{Q,y}^{\omega_S}$ are defined by (\ref{e:ct}).
\end{proposition}

\begin{proof}
Put $k^T = k_H^T$, and take $k_Q^T$ from Section \ref{s:rec}.
We prove the identity
\begin{equation}
  k^T(f^y; xy) = \sum_{Q \supset P_0}\sum_{\delta \in Q(F)\backslash H(F)}
  \Gamma'_Q\bigl(H_Q(\delta x) - T_Q,-H_Q(k_{Q,\delta x}y)\bigr)k_Q^T(f; \delta x).
  \label{e:kcov}
\end{equation}
Here $k_{Q,z} \in K_H$ is the compact component of the Iwasawa decomposition of $z$ relative
to $Q$.

For the $P$-kernel at $\delta x$, put $h = H_P(\delta x) - T_P$, $c = H_P(k_{P,\delta x}y)$.
If $P \subset Q$, then
$k_{P,z}k_{Q,z}^{-1} \in Q(\mathbb A) \cap K_H$,
so
$c_Q = \pr_Q c = H_Q(k_{Q, \delta x}y)$.
Expanding the chamber factor and $k_Q^T$ in (\ref{e:kcov}), we obtain the coefficient
\[
  \sum_{P \subset Q \subset R}(-1)^{\dim\mathfrak a_P^Q}\widehat\tau_P^Q(h)\tau_Q^R(h)
    = \delta_{P, R}
\]
of~$(-1)^{\dim\mathfrak a_R^H}\widehat\tau_R^H(h_R + c_R)$.
This leaves~$(-1)^{\dim\mathfrak a_P^H}\widehat\tau_P^H(h + c)$,
as~on the~left-hand side of~(\ref{e:kcov}).
In~(\ref{e:kcov}) insert the factor \(\omega_S(y)\omega(x)\) and unfold
the sum over \(Q(F)\backslash H(F)\). The two formulas for \(x = nmk\) are
\[
  \vol\bigl(N_Q(F)\backslash N_Q(\mathbb A)\bigr) = 1, \qquad
  \omega(nmk) = \omega(m)\omega_S(k_S).
\]
The term for \(Q = LN_Q\) yields \(\iota_Q\)
times the truncated \(L\)-kernel at \(T^L\) for \(f_{Q,k}\), as in Subsection~\ref{s:cont}.
This kernel is constant along~\(A_L (\mathbb{A})\), so integrate first over the center.
Set~\(W = \mathfrak{a}_L^H\) and regard~\(\Lambda = B_L/B_H\) as a full lattice in~\(W\)
(Subsection~\ref{s:height}).
For the central quotient we have the degree map
\begin{equation*}
  C = A_H(\mathbb{A})A_L(F)\backslash A_L(\mathbb{A}), \qquad
  \pi:C \longrightarrow \Lambda, \qquad
  [a] \longmapsto H_L(a) \bmod B_H,
\end{equation*}
and the chamber factor at~\( a \) depends only on~\( \pi([a]) \).
Consequently we need only average the character over~\( \ker \pi \). This gives
\begin{equation*}
  \omega(a)\int_{\ker\pi}\omega(c)\,dc = \omega(a)\mathbf{1}_{\{\omega|_{\ker\pi} = 1\}}.
\end{equation*}
We may therefore assume that~\( \omega \) is trivial there.
Its character~\( \chi \) on~\( \Lambda \) extends to~\( \nu_L \).
Put~\( \theta_L = \omega|_L(\nu_L \circ H_L)^{-1} \)
(Subsection~\ref{s:height}).

Lift~\( w \in \mathfrak{c}_L \) to~\( d_w \in D_L \) with image~\( h_w \) in~\( W \).
The degrees in~\( [H] \) above~\( w \) form the coset~\( d_w + \Lambda \) modulo~\( B_H \).
Fix~\( k \), set~\( g_k(v) = \Gamma'_Q(v, -\pr_W H_Q(ky)) \)
and~put
\[
  P_{w, k}(t) = \sum_{\lambda \in \Lambda}\chi(\lambda)\,g_k(h_w + \lambda - t), \qquad
  t \in W.
\]
Put~\( \Lambda_0 = \ker \chi \), \( D = \Lambda/\Lambda_0 \).
Reindexing gives
\( P_{w, k}(t + \ell) = \chi(\ell) P_{w, k}(t) \ (\ell \in \Lambda) \),
so~\( \Lambda_0 \) is a period lattice. Since~\( g_k \) has compact support, \( P_{w, k} \) is bounded and piecewise constant.
Its mean with respect to Haar probability on~\(W/\Lambda _0\) is
\[
  \int _{W/\Lambda _0} P_{w, k}(t)\,d\bar{t}
 = \frac{\sum _{r \in D}\chi (r)}{\covol (\Lambda _0)}\int _W g_k(v)\,dv
 = \frac{\mathbf{1}_{\{\chi = 1\}}}{\covol (\Lambda)}\,u_Q(k, y),
\]
where we have used character orthogonality and~\(\covol (\Lambda _0) = |D|\covol (\Lambda)\).
For the first equality fix a fundamental domain~\(\mathcal{D}_0\) for~\(\Lambda _0\).
Write~\(\lambda = r+\lambda_0\), with~\(r\) representing a class in~\(D\).
The substitution~\(v = h_w + r + \lambda _0 - t\) gives the domains
\(h_w + r + \lambda _0 - \mathcal{D}_0\), \(\lambda _0 \in \Lambda _0\),
which tile~\(W\) up to null sets. The integral for each class is therefore the integral over the whole space multiplied by~\(\chi(r)\).

For~sufficiently regular~$T$, the sector~$w$ contribution of~$Q$ at~$k$, with weight~$\omega _S (y) \omega (k)$ in~the~$k$-integral, is
\begin {equation*}
  \iota _Q\kappa _{L/H}\,\nu _L(d_w)\,P_{w, k}(T_Q)\, \Phi _{L, S}^{\theta _L}(T^L, w; f_{Q, k}).
\end {equation*}
At~degree~$d_w + \lambda$, factoring out~$\nu _L (d_w) \chi (\lambda)$ leaves~(\ref {e:trunc}).

For~fixed~$y$, $(H_Q (ky), f_{Q, k})$ takes only finitely many values,
by~local constancy on~$K_H$ (Lemma~\ref{t:ct}). Thus on the cone we~have
a finite sum of~products in~separate variables~$T_Q$ and~$T^L$,
each with a~unique continuation by~Theorem~\ref{t:rec}.
Lemma~\ref{t:iter} permits us~to~average first in~$T_Q$ (Lemma~\ref{t:extr})
and then to~extract in~$T^L$ at~$T_{0, L}$.
For~$\Phi = \Phi _{L, S}^{\theta _L} (\, \cdot \,, w; f_{Q, k})$,
\begin {equation*}
  \mathcal {E}_{T_{0, H}}\!\left (P_{w, k}(T_Q)\Phi (T^L)\right)
    = \left (\int _{W/\Lambda _0} P_{w, k}(t)\,d\bar {t}\right)\mathcal {E}_{T_{0, L}}\Phi.
\end {equation*}

Cancel~$\kappa _{L/H} = \covol (\Lambda)$.
Thus~$\chi = 1$ and~triviality on~the compact kernel together say that~$\omega|_{A_L (\mathbb {A})} = 1$.
Then $\nu _L$ descends to~$\mathfrak {c}_L$, with~$\nu _L (w) \theta _L (m) = \omega (m)$
on~sector~$w$.
Summing over~$w$ and~integrating~$\iota _Q \omega (k) u_Q (k, y) f_{Q, k}$
gives, by~(\ref {e:ct}),
the~$Q$-term~$\omega _S (y) J_{L, S}^{\omega|_L} (f_{Q, y}^{\omega _S})$.

For~$R = n^{-1}Qn$, choose representatives~$n \in N_H(M_0)(F)$ and~$\kappa \in N_H(M_0)(\mathbb{A}) \cap K_H$
of~$w \in W_0^H$ carrying the positive Levi chamber
of~$R$ to~that of~$Q$, and put~$t_w = n\kappa^{-1} \in M_0(\mathbb{A})$.
Since~$H_{M_0}(M_0(F)) = H_{M_0}(M_0(\mathbb{A}) \cap K_H) = \{0\}$,
the~height cocycle is~well-defined:
\begin{samepage}
\begin{equation*}
  h_w = H_{M_0}(t_w), \quad h_{wv} = h_w + wh_v, \quad
  T_0 = |W_0^H|^{-1}\sum_{v \in W_0^H}h_v, \quad h_w = T_0 - wT_0.
\end{equation*}
\end{samepage}%
Rational transport and right translation give
\begin{equation*}
  x_Q = nx_R\kappa^{-1}: \quad dx_Q = dx_R, \qquad
  T \longmapsto wT + h_w, \qquad
  \omega(x_Q) = \omega(\kappa)^{-1}\omega(x_R).
\end{equation*}
Since~$wT_0 + h_w = T_0$, affine covariance of~extraction gives
\begin{equation*}
  J_{L_Q, S}^{\omega|_{L_Q}}(g)
    = \omega(\kappa)^{-1}J_{L_R, S}^{\omega|_{L_R}}\bigl(g(\kappa(\cdot)\kappa^{-1})\bigr).
\end{equation*}
For~$E \in \{F_v, F_S, \mathbb{A}\}$, the~identity~$\kappa = t_w^{-1}n$ and~inner invariance
give
\begin{equation*}
  (\Ad\kappa)^*dh_H = dh_H, \qquad (\Ad\kappa)^*dk = dk,
\end{equation*}
\begin{equation*}
  (\Ad\kappa)^*dh_{L_Q} = dh_{L_R}, \qquad
  (\Ad\kappa)^*dn_Q = j_{\kappa, E}\,dn_R, \quad j_{\kappa, E} > 0.
\end{equation*}
Comparing Iwasawa formulas yields
\begin{equation*}
  \iota_Qj_{\kappa, E} = \iota_R.
\end{equation*}
In~(\ref{e:ct}), substitute~$k_{\mathrm{old}} = \kappa k$ and~$n_Q = \kappa n_R\kappa^{-1}$.
Since~$\omega(\kappa) = \omega_S(\kappa_S)$,
for~$l \in L_R(F_S)$,
\begin{equation*}
  f_{Q, y}^{\omega_S}(\kappa l\kappa^{-1})
  = \frac{\iota_Q^H(F_S)j_{\kappa, F_S}}{\iota_R^H(F_S)}
  \omega(\kappa)f_{R, y}^{\omega_S}(l), \qquad
  J_{L_Q, S}^{\omega|_{L_Q}}(f_{Q, y}^{\omega_S})
  = J_{L_R, S}^{\omega|_{L_R}}(f_{R, y}^{\omega_S}).
\end{equation*}
The~$W_0^H$-orbit of~a~standard~$Q$ has size~$|W_0^H|/|W_0^{L_Q}|$.
Averaging over the~orbit gives the~coefficient in~(\ref{e:gcov}).
In (\ref{e:lcov}), the sum already runs over all~$Q \in \mathcal{F}^H(M)$.
\end{proof}

For~$Q = H$, we~have~$u_H = 1$ and~$f_{H, y}^{\omega_S} = A_\omega f$,
where
\begin{equation*}
  (A_\omega f)(g) = \int_{K_{H, S}}\omega_S(k)f(k^{-1}gk)\,dk.
\end{equation*}
For~$Q \neq H$, we~have~$u_Q(k, 1) = 0$.
At~$y = 1$, formulas~(\ref{e:lcov}) and~(\ref{e:gcov}) give~$D(A_\omega f) = D(f)$ for both
distributions
$D = J_M^{H, \omega_S}(u, \cdot)$
and~$D = J_{H, S}^\omega$.

\section{Construction of the global coefficients}\label{s:coef}

In~lower rank the coefficients will already be known. On subtracting the proper
Levi sum we shall use the following description of equivariant distributions.

\begin{lemma}\label{t:orb}
Suppose that an~\( \omega_S \)-equivariant distribution~\( D \) on~\( H(F_S) \)
annihilates every test function vanishing on~\( U = \mathcal{U}(H)(F_S) \).
Then~\( D \) is a Radon measure with a unique expression
\begin{equation*}
  D = \sum_{u:\,\omega_S|_{Z_H(u)(F_S)} = 1}c_u O^H_{u, \omega_S},
\end{equation*}
where~\( u \) ranges over orbit representatives and~\( c_u = 0 \) for all but finitely many~\( u \).
\end{lemma}

\begin{proof}
Take~a compact open~\( C \subset U \). Finitely many compact open subsets of~\( H(F_S) \)
cover~\( C \) without meeting \( U \setminus C \). Write~\( V \) for their union.
Since~\( \mathbf{1}_V|_U = \mathbf{1}_C \), restriction~\( R: C_c^\infty(H(F_S)) \to C_c^\infty(U) \)
is onto. By hypothesis \( D = \overline{D} \circ R \).

The~open orbits give the first coefficients in the desired orbital expansion. In fact, uniqueness of Haar measure on
the group gives~\( \overline{D}|_{\mathcal{O}_u} = c_u O^H_{u, \omega_S} \) on each such
orbit~\( \mathcal{O}_u \) with~\( \omega_S|_{Z_H(u)(F_S)} = 1 \). On the others the restriction
is zero. Proposition~\ref{t:meas} allows extension by zero to Radon measures on~\( H(F_S) \).
After~subtraction only the closed complement supports the difference.
Repeat the procedure there. Each orbit in turn becomes open and determines
its coefficient~\( c_u \), since there are finitely many orbits (Proposition~\ref{t:spr}).
\end{proof}

\begin{proof}[Proof of~Theorem~\ref{t:main} (the~expansion and~the~coefficients)]
Assume the theorem below the semisimple rank of \( H \).
If~\( M \) is admissible then every~\( L \supset M \) is admissible (\( A_L \subset A_M \)).
Form the proper Levi sum~\( B \) by induction and subtract it from~\( J_{H, S}^\omega \) to get~\( R \).
\begin{equation}
  B _{H, S} ^\omega
  = \sum _{\substack{M \in \mathcal{L} _\omega ^H\\M \neq H}}c _M ^H
  \sum _u\bigl\langle a ^{M, \omega\vert _M}(S, u), J _M ^{H, \omega _S}(u, \cdot)\bigr\rangle,
  \qquad
  R _{H, S} ^\omega = J _{H, S} ^\omega - B _{H, S} ^\omega.
  \label{e:levi}
\end{equation}
Sum~(\ref{e:lcov}) over the terms of~$B$ and subtract the result from
(\ref{e:gcov}) for~$J$. For each~$Q \neq H$ the two contributions cancel
by the induction hypothesis and the identity~$c_M^H = c_{L_Q}^H c_M^{L_Q}$.
Using~$B(A_\omega f) = B(f)$ in the remaining term~$Q = H$, we get
\begin{equation}
  R_{H, S}^\omega(f^y) = \omega_S(y)R_{H, S}^\omega(f).
  \label{e:equiv}
\end{equation}
Both~$J$ and~$B$ annihilate functions with~$f|_U = 0$.
Hence~(\ref{e:equiv}) allows us to~apply Lemma~\ref{t:orb} to~$R$.
The~measure $R$ is~Radon, as~is~$J = B + R$.

For~$v \in S$ and a~closed~$F$-union of~orbits~$Z$, put~$E_Z = \{g:g_v \in Z(F_v)\}$.
By~Subsection~\ref{s:out},
$1 \geq \rho_n\downarrow\mathbf{1}_{E_Z}$.
Dominated convergence for~$|J_{H, S}^\omega|$ and Theorem~\ref{t:loc} give
\begin{equation}
  \int _{E _Z} f\,dJ _{H, S} ^\omega
  = \lim _{n \to \infty}J _{H, S} ^\omega(f\rho _n)
  = \sum _{Y \subset Z}J _{Y, S} ^{H, \omega}(f).
  \label{e:Z}
\end{equation}

Taking the difference of~(\ref{e:Z}) for~$\overline{Y}$ and~$\overline{Y} \setminus Y$ gives
\begin{equation}
  J_{H, S}^\omega\big|_{\{g:g_v \in Y(F_v)\}} = J_{Y, S}^{H, \omega}.
  \label{e:strat}
\end{equation}
Applying~(\ref{e:strat}) for~all~$v \in S$ shows that~$J_{Y, S}^{H, \omega}$ is~concentrated on~$Y_S = \prod_{v \in S}Y(F_v)$.
If~$Y(F) = \varnothing$, the orbit does not occur in~the original kernels and~$J_{Y, S}^{H, \omega} = 0$.
Each term of~$B$ is concentrated on~$Y_S$ for~$Y = \Ind_M^H\mathcal{O}_u$, and
$Y (F) \neq \varnothing$ by~Proposition~\ref{t:ind}.
Hence~$R = J - B$ is~concentrated on~$\bigcup_{Y (F) \neq \varnothing} Y_S$.
Proposition~\ref{t:rat} gives a~global representative for~each tuple of~local orbits in~this
union.
The~expansion of~Lemma~\ref{t:orb} takes the~form
\begin{equation}
  R_{H,S}^\omega=\sum_{u \in \mathcal{U}_\omega (H,S)}
  \bigl \langle a^{H,\omega} (S,u),O^H_{u,\omega_S} \bigr \rangle.
  \label{e:rexp}
\end{equation}
Now~\( J=B+R \) gives~(\ref{e:exp}).
Restricting as~in~(\ref{e:strat}) retains only the~terms with~\( \Ind_M^H \mathcal{O}_u=Y \).

To~read off one~coefficient, fix~\( u \in \mathcal{U}_\omega (H,S) \).
By~linear independence of the~finitely many orbital measures we~can choose
\( \varphi_u \in C_c^\infty (H (F_S)) \) with~\( O^H_{z,\omega_S} (\varphi_u)=\delta_{z,u} \)
for~\( z \in \mathcal{U}_\omega (H,S) \). Evaluate~(\ref{e:rexp}) on~this function.
We obtain
\begin{equation}
  a^{H,\omega} (S,u)=R_{H,S}^\omega (\varphi_u)
=J_{H,S}^\omega (\varphi_u)-B_{H,S}^\omega (\varphi_u).
  \label{e:extr}
\end{equation}
Here~$B$ is~known by induction. Changing~$\varphi_u$ by~a~function annihilated
by~all the orbital measures in~(\ref{e:rexp}) plainly has~no effect.
On the~other hand~(\ref{e:extr}) depends on~$\omega$ at~the~places outside~$S$ as~well.

Suppose~$u = 1$. For~$P = MN$ proper,
$\dim\Ind_M^H\mathcal O = \dim\mathcal O + 2\dim N > 0$.
By~Theorem~\ref{t:sing} and~Corollary~\ref{t:prod}, $B$ has~no mass at~$1$.
Thus we~need only the identity term~$f(1)\int_{[H]}\omega(x)\,dx$ of~$J$.
The~integral is~$\vol([H])$ for~$\omega=1$. Otherwise choose~$y$ with~$\omega(y)\ne1$
and~translate by~$y$ on the~right. The~integral is then zero, proving~(\ref{e:id}).
In semisimple rank zero~$\mathcal{U}(H)(F) = \{1\}$, which starts the~induction.
\end{proof}

\section{Change of coefficients under enlargement of \texorpdfstring{$S$}{S}}

Let~$R = S' \setminus S$, where~$S \subset S'$.
Keep the character~$\omega$ and the product measures on~the stabilizers fixed.
The extension~$Ef = f \otimes \mathbf{1}_{K_{H, R}}$
induces an operator~$E^*$ on
distributions: $(E^*D)(f) = D(Ef)$.
To~admissible~$u, u'$ with~$u'|_S = g^{-1}ug$, $g \in H(F_S)$, associate the two scalars
\begin{equation}
  b_R^\omega(u') = \prod_{v \in R}O^H_{u'_v, \omega_v}(\mathbf{1}_{K_{H, v}}),
  \qquad
  \beta(u'; u) = b_R^\omega(u')\omega_S(g)^{-1}.
\end{equation}
By admissibility of $u$, the value $\beta(u'; u)$ is independent of $g$.

\begin{theorem}
The scalar coefficients satisfy
\begin{equation}
  a^{H, \omega}(S, u)
  = \sum_{u' \mapsto u}\beta(u'; u)a^{H, \omega}(S', u') + C_{S, S'}^\omega(\varphi_u),
  \label{e:tc}
\end{equation}
where
\begin{equation}
  C_{S,S'}^\omega = E^*B_{H,S'}^\omega - B_{H,S}^\omega.
  \label{e:corr}
\end{equation}
The right-hand side is the same for every~$\varphi_u$ with~$O^H_{z, \omega_S}(\varphi_u) = \delta_{z, u}$
for~$z \in \mathcal{U}_\omega(H, S)$.
The formulas are compatible with~$F$-isomorphisms transporting~$\omega$, the Levi, parabolic,
and compact subgroups, the measures, heights, and reference points.
\end{theorem}

\begin{proof}
Since~$f \otimes \mathbf{1}_{K_H^S} = (Ef) \otimes \mathbf{1}_{K_H^{S'}}$,
we~have~$J_{H, S}^\omega = E^*J_{H, S'}^\omega$,
hence
\begin{equation}
  R_{H,S}^\omega = E^*R_{H,S'}^\omega + C_{S,S'}^\omega.
  \label{e:rtrans}
\end{equation}
By Fubini and the substitution $z = gx$, for $u' \mapsto u$ we obtain
$E^*O^H_{u', \omega_{S'}} = \beta(u'; u)O^H_{u,\omega_S}$.

Evaluate (\ref{e:rtrans}) on the test function used in (\ref{e:extr}) to obtain (\ref{e:tc}).
$C_{S,S'}^\omega$ is a linear combination of orbital measures.
Any two such tests give the same integral against each summand.

Applying~(\ref{e:levi}) to~both terms of~(\ref{e:corr}) gives
\begin{equation}
  C_{S,S'}^\omega(\varphi_u)
  = \sum_{\substack{M \in \mathcal L_\omega^H\\M \ne H}}c_M^H
  \biggl[\,\sum_{z'}a^{M,\omega|_M}(S',z')J_M^{H,\omega_{S'}}(z',E\varphi_u)
    - \sum_z a^{M,\omega|_M}(S,z)J_M^{H,\omega_S}(z,\varphi_u)\biggr].
  \label{e:lcorr}
\end{equation}

In~the first sum, (\ref{e:split}) separates the two sets of~places for each~$z'$ in~(\ref{e:lcorr}).

Care is needed with the second correction in applying~(\ref{e:corr}) twice.
It must be evaluated on the extension~\(f'\) of~\(f\) to~\(S'\). Extending this function once more gives the direct extension~\(f''\) to~\(S''\).
The terms in~\(B_{H, S'}^\omega(f')\) cancel, so
\begin{equation}
  C_{S, S''}^\omega = C_{S, S'}^\omega + E_{S, S'}^*C_{S', S''}^\omega.
\end{equation}
For the orbital part, let~$P_{S, S'}$ be the matrix of~the pullback.
Fix a~class~$u'$ at~$S'$.
We~computed the pullback of its orbital measure above, so we~know the entire column for~$u'$.
It has~$\beta(u'; u)$ in~the row corresponding to~the restriction~$u$ and zeros elsewhere.
In particular~$P_{S,S''} = P_{S,S'}P_{S',S''}$ by composition.

For an~$F$-isomorphism~$\alpha:H \to H'$, substitute~$x' = \alpha(x)$ in~(\ref{e:trunc}).
This transports the kernels and commutes with regularization and extraction.
The transported orbital expansion has unique coefficients, so
$a^{H', \omega \circ \alpha^{-1}}(S, \alpha(u)) = a^{H, \omega}(S, u)$.
For~$c \in H(F)$ the phases outside~$S$ and at~$S$ are reciprocal since~$\omega(c) = 1$.
\end{proof}

\section{Reconstruction of the truncated distributions}

Let~$J_{H, S}^\omega(z; f)$ denote the extraction of~the integral~(\ref{e:trunc}) in~the sector~$z$.
To~each~$\rho \in \widehat{\mathfrak{c}}_H$,
associate the character
$\omega_\rho(x) = \rho(H_H(x) \bmod B_H)$
on~$H(\mathbb{A})$.

\begin{proposition}
Under condition~(\ref{e:omega}), for~$z \in \mathfrak{c}_H$ and~$f \in C_c^\infty(H(F_S))$,
\begin{equation}
  J_{H, S}^\omega(z; f) = |\mathfrak{c}_H|^{-1}\sum_{\rho \in \widehat{\mathfrak{c}}_H}
  \rho(z)^{-1}J_{H, S}^{\omega\omega_\rho}(f).
  \label{e:finv}
\end{equation}
The formula holds for both kernels~$k_H^T, k_Y^T$ before extraction and for each~$J_{Y, S}^{H, \omega}$ after extraction.
\end{proposition}

\begin{proof}
On~$\mathfrak{c}_H$, we~have~$\mathbf{1}_{w = z} = |\mathfrak{c}_H|^{-1}\sum_\rho\rho(z)^{-1}\rho(w)$.
Substituting~$w = H_H(x) \bmod B_H$ in~(\ref{e:trunc}), we~continue and extract the sum term by~term.
For~(\ref{e:exp}), we~have~$(\omega\omega_\rho)|_{A_H(\mathbb{A})} = 1$.
The right-hand side of~(\ref{e:exp}) involves the global character~$\omega\omega_\rho$.
\end{proof}

\begin{corollary}
Use~(\ref{e:exp}) and~(\ref{e:finv}), the constant terms, and the height-lattice sums along
strict Levi chains.
These data determine~(\ref{e:trunc}) in~sector~$z \in \mathfrak{c}_H$ for every~$T \in V_{\mathbb{Q}}$, with all periodic coefficients and all wall values of the arithmetic
continuation.
\end{corollary}

\begin{proof}
For standard~\( L \) with~\( \omega|_{A_L(\mathbb{A})^1} = 1 \), apply~(\ref{e:finv})
to~the residual character to~obtain
\begin{equation*}
  \mathbf{J}_{L, w}
    = \frac{1}{|\mathfrak{c}_L|}\sum_{\rho
    \in \widehat{\mathfrak{c}}_L} \rho(w)^{-1}J_{L, S}^{\theta_L\omega_\rho}.
\end{equation*}
Formula~(\ref{e:exp}) determines the extracted vector in
\( \boldsymbol{\Phi}(T) = \mathsf{T}(T, X)\mathsf{A}(X)^{-1}\mathbf{J} \)
for rational~\( X \).
Inversion along strict chains (Theorem~\ref{t:rec}) gives the family at~every rational~\( T \),
even on~walls. Pure tensors span the test space, and~(\ref{e:split}) gives their
local weighted orbital factors and constant terms.
\end{proof}

\begin{proposition}
Take~$\nu_H = 1$.
Theorem~\ref{t:rec} reconstructs~(\ref{e:trunc}) for~$H$ independently of~the choices~$\nu_L$
for $L \neq H$.
On~sector~$w$ the change from~$\nu_L$ to~$\nu_L\rho_L$, where~$\rho_L \in \widehat{\mathfrak{c}}_L$,
multiplies the integral and its extraction by the same
scalar~$\rho_L(w)^{-1}$.
\end{proposition}

\begin{proof}
Two extensions~$\nu_L$ of~the same character of~$B_L$ differ by~a~character~$\rho_L$ of~the quotient~$D_L/B_L$, with $\rho_H = 1$.
Since~$\theta'_L = \theta_L(\rho_L \circ H_L)^{-1}$,
the same scalar~$\rho_L(w)^{-1}$ appears
in~sector~$w$ before and after extraction.

For~$R = \operatorname{diag}_{(L, w)}\rho_L(w)$,
we~obtain
\begin{equation*}
  \boldsymbol{\Phi}' = R^{-1}\boldsymbol{\Phi}, \qquad
  \mathbf{J}' = R^{-1}\mathbf{J}, \qquad
  \mathsf{T}' = R^{-1}\mathsf{T} R, \qquad
  A' = R^{-1}AR.
\end{equation*}
Consequently,
$\mathsf{T}'(A')^{-1}\mathbf{J}' = R^{-1}\mathsf{T} A^{-1}\mathbf{J}$.
Since~$\rho_H = 1$, the components with~$L = H$ remain unchanged.
\end{proof}

This proves all the assertions of~Theorem~\ref{t:main}.

\section*{Acknowledgements}

The author is very grateful to~Valery Gritsenko for his support and attention to~this paper.
He would especially like to~thank Michael Harris for suggesting the problem and for valuable
comments.
The research has been funded within the framework of~the project “International academic
cooperation” HSE University (HSE-BR-2025-060).

\begin{flushleft}
\small
\hspace*{2em}\textsc{International laboratory for mirror symmetry and automorphic forms, HSE University, Moscow}\\
\hspace*{2em}\textsc{Department of Mathematics, National Research University Higher School of Economics, Moscow}\\
\hspace*{2em}\textit{Email address:} \texttt{kiwiladny@gmail.com}
\end{flushleft}


\begin{thebibliography}{McN}
\bibitem[Ar1]{Ar1}
J. Arthur, \emph{The local behaviour of weighted orbital integrals}, Duke Math. J. \textbf{56} (1988), no. 2, 223--293.

\bibitem[Ar2]{Ar2}
J. Arthur, \emph{The invariant trace formula. I. Local theory}, J. Amer. Math. Soc. \textbf{1} (1988), no. 2, 323--383.

\bibitem[Ar3]{Ar3}
J. Arthur, \emph{An introduction to the trace formula}, in \emph{Harmonic Analysis, the Trace Formula, and Shimura Varieties}, Clay Math. Proc. \textbf{4}, Amer. Math. Soc., 2005, 1--263.

\bibitem[Ar4]{Ar4}
J. Arthur, \emph{A measure on the unipotent variety}, Canad. J. Math. \textbf{37} (1985), no. 6, 1237--1274.

\bibitem[Le]{Le}
B. Lemaire, \emph{Développement fin de la contribution unipotente à la formule des traces sur un corps global de caractéristique $p > 0$, I}, preprint, arXiv:2212.03792, version 4, January 10, 2024.

\bibitem[LL]{LL}
J.-P. Labesse and B. Lemaire, \emph{La formule des traces tordue pour un corps global de caractéristique $p > 0$},
Memoirs of the European Mathematical Society, vol. 20 (2025), EMS Press, Berlin.

\bibitem[McN]{McN}
G. J. McNinch, \emph{Nilpotent orbits over ground fields of good characteristic}, Math. Ann. \textbf{329} (2004), 49--85.

\bibitem[MT]{MT}
G. J. McNinch and D. M. Testerman, \emph{Nilpotent centralizers and Springer isomorphisms}, J. Pure Appl. Algebra \textbf{213} (2009), no. 7, 1346--1363.

\bibitem[Ta]{Ta}
J. Taylor, \emph{Generalized Gelfand--Graev representations in small characteristics}, Nagoya Math. J. \textbf{224} (2016), no. 1, 93--167.
\end{thebibliography}
\end{document}